\documentclass{amsart}

\usepackage{color}
\usepackage{graphicx}
\usepackage{amscd}
\usepackage{amsmath}
\usepackage{ascmac}
\usepackage{cases}
\usepackage{amssymb}
\usepackage{amsfonts}
\usepackage{amsthm}
\usepackage[all]{xy}
\usepackage{enumerate}
\usepackage{wrapfig}

\theoremstyle{definition}
\newtheorem{Thm}{{\bf Theorem}}[section]

\newtheorem{Prop}[Thm]{{\bf Proposition}}
\newtheorem{Cor}[Thm]{{\bf Corollary}}

\newtheorem{Def}[Thm]{{\bf Definition}}
\newtheorem{Rem}[Thm]{{\bf Remark}}

\newcounter{Exami}

\newcommand{\bnu}{{\boldsymbol \nu}}

\newcommand{\bt}{{\bold t}}

\newcommand{\cA}{{\mathcal A}}
\newcommand{\cG}{{\mathcal G}}
\newcommand{\cO}{{\mathcal O}}

\newcommand{\cD}{{\mathcal D}}

\newcommand{\cC}{{\mathcal C}}

\newcommand{\cF}{{\mathcal F}}
\newcommand{\cE}{{\mathcal E}}

\newcommand{\Tr}{\mathop{\rm Tr}\nolimits}

\newcommand\Spec{\mathop{\rm Spec}\nolimits}

\newcommand{\res}{\mathop{\sf res}\nolimits}

\newcommand\lra{\longrightarrow}
\newcommand\ra{\rightarrow}

\title[Derivation of Painlev\'e VI via Kodaira--Spencer]{Derivation of the Painlev\'e VI Equation and the Garnier System via Kodaira--Spencer Theory}
\author[A. Komyo]{Arata Komyo}
\address{Department of Material Science, Graduate School of Science, 
University of Hyogo, 2167 Shosha, Himeji, Hyogo 671-2280, Japan}
\email{akomyo@sci.u-hyogo.ac.jp}

\keywords{Garnier system, Painlev\'e VI equation, Quasi-parabolic connections, 
Isomonodromic deformation, Kodaira--Spencer theory, Apparent singularities, 
Companion normal form.}
\subjclass[2020]{Primary 34M55; Secondary 14D20, 53D30, 32G34}

\date{\today}

\numberwithin{equation}{section}

\begin{document}

\maketitle

\begin{abstract}
We present a direct algebro-geometric derivation of Okamoto's Hamiltonian form 
of the Garnier system from the viewpoint of isomonodromic deformations. 
Using the deformation theory of quasi-parabolic connections developed by Inaba--Iwasaki--Saito and Inaba, 
together with the Kodaira--Spencer theory for $(\mathbb{P}^1, D(\mathbf{t}))$, 
we intrinsically formulate the isomonodromic deformation as a splitting of the tangent bundle over the moduli space of connections. 
By applying the companion normal form and constructing a universal family 
of quasi-parabolic connections parametrized by the apparent singularities and accessory parameters, 
we explicitly compute the Kodaira--Spencer map, infinitesimal deformations, 
and the corresponding isomonodromic 2-form. This computation naturally yields Darboux coordinates 
and recovers Okamoto's Hamiltonians $K_i$ for the Garnier system. 
Unlike previous approaches that rely on the residue-trace formula, 
our framework directly connects isomonodromic deformations with Kodaira--Spencer classes, 
providing a conceptual basis that is expected to be applicable 
to future studies of Painlev\'e-type equations on curves of genus $g \geq 1$.
\end{abstract}

\section{Introduction}

Let $n$ be a positive integer with $n\geq 4$.
The $(n-3)$-variable {\it Garnier system}
is the completely integrable Hamiltonian system \cite{Gar, Ok86}
\begin{equation}\label{GarnierSystem_Intro}
\left\{ 
\begin{aligned}
\frac{\partial q_j}{\partial t_i} &=  \frac{\partial K_i}{\partial \eta_j} \\
\frac{\partial \eta_j}{\partial t_i} &=  -\frac{\partial K_i}{\partial q_j}
\end{aligned}
\right. 
\qquad (i,j=1,2,\ldots,n-3),
\end{equation}
where $t_1,\ldots,t_{n-3}$ are pairwise distinct complex variables, and
\begin{equation}\label{GarnierSystem_Hamil_Intro}
K_i = M_i \sum_{k=1}^{n-3} M^{k,i} \left\{ \eta_k^2  
-  \sum_{m=1}^{n-1} \frac{\kappa_m -\delta_{im}}{q_k - t_m} \eta_k
+\frac{\theta_1\theta_2}{q_k (q_k-1)}\right\}
\end{equation}
with $t_{n-2}=0$, $t_{n-1}=1$.
Here $\kappa_1,\ldots,\kappa_{n-1}, \theta_1,\theta_2$ are
some constant parameters with 
$\sum_{i=1}^{n-1}\kappa_i+\theta_1+\theta_2 =1$, and 
$M_i$ and $M^{k,i}$ are defined by
$$
\left\{ 
\begin{aligned}
&M_i = - \frac{\Lambda (t_i)}{T'(t_i)} && i=1,2,\ldots,n-3 \\
&M^{k,i} = \frac{T(q_k)}{(q_k-t_i) \Lambda'(q_k)} && i,k =1,2,\ldots,n-3
\end{aligned}
\right.
$$
with $T(x) = \prod_{i=1}^{n-1}(x-t_i)$
and
$\Lambda (x) = \prod_{j=1}^{n-3}(x-q_j)$.
When $n=4$, 
we have 
$$
K_1=
\frac{\eta^2 q (q-1)(q-t) 
- \eta \left(\kappa_1 (q-1)(q-t) + \kappa_2 q(q-t) +(\kappa_3-1) q(q-1) \right) 
+ \theta_1 \theta_2 (q-t)}{t(t-1)}.
$$
It is the well-known Hamiltonian of the Painlev\'e VI equation. 
So the Garnier system is a generalization of the Painlev\'e VI equation.
The purpose of the present paper 
is to derive the Garnier system \eqref{GarnierSystem_Intro}
from an algebro-geometric point of view.

It is well-known that the $(n-3)$-variable Garnier system 
is obtained from 
the isomonodromic deformation of the rank 2 Fuchsian equations with
regular singular points at $t_1,\ldots,t_{n-1},\infty$
with $t_{n-2}=0$ and $t_{n-1}=1$.
Here the table that consists of the eigenvalues of the residue matrices 
at each of the singular points is 
\begin{equation}\label{Riemann_Sch_Intro}
\begin{pmatrix}
 x=t_1 & \ldots & x=t_{n-1}  & x = \infty \\ 
 0& \ldots & 0  &  \theta_1 \\
 \kappa_{1} & \ldots & \kappa_{n-1} & \theta_2 
\end{pmatrix}
\end{equation}
with the Fuchs relation
\begin{equation}\label{Fuchs_rel_Intro}
\sum_{i=1}^{n-1}\kappa_i+\theta_1+\theta_2 =1.
\end{equation}
There are several approaches to deriving the Garnier system from isomonodromic deformations, such as
\begin{itemize}
  \item[(1)] using the integrability condition of the system of linear differential equations (see \cite{Fuchs, Gar, Ok86}),
  \item[(2)] using the Schlesinger system (see, e.g., \cite[Section 5]{Sak18}), and
  \item[(3)] using the isomonodromic 2-form 
  (also known as the isomonodromy 2-form or fundamental 2-form) 
  (see \cite[Lemmas 6--8]{Iwa92}, \cite[Theorem 1.1 and Lemma 4.28]{DM07}).
\end{itemize}
In the present paper, we adopt approach (3).

There are geometric perspectives from which to formulate the isomonodromic 2-form.
First, one has a natural 2-form on the family of character varieties constructed 
via the Atiyah--Bott--Goldman symplectic form.
The isomonodromic 2-form is then obtained as the pull-back of this 2-form 
to the family of moduli spaces of Fuchsian equations over the configuration space of singular points 
under the Riemann--Hilbert map (\cite{Iwa92}, \cite{Kawa03}).
This formulation relies on the fact that the natural symplectic structure 
on the moduli space of Fuchsian equations coincides with the pull-back 
of the natural symplectic structure on the character variety under the Riemann--Hilbert map 
(see \cite{Iwa92}, \cite{Hitchin}, \cite{Boal}).
Second, the isomonodromic 2-form can be constructed directly on the family of moduli spaces 
of Fuchsian equations using the integrability condition 
(see, e.g., \cite{Krich02}, \cite{DM07}, \cite{Yamakawa-1}, \cite{Ko2022}, \cite{Ina23}).
In this paper, we follow this second formulation.

To derive the Garnier system, we require Darboux coordinates on the moduli space of Fuchsian equations.
To construct these coordinates, we utilize the theory of apparent singularities, 
which has been studied in \cite{Ok86}, \cite{Iwa1}, \cite{Obl05}, \cite{DM07}, 
\cite{Szabo13}, \cite{KS19}, \cite{DiarraLoray}, \cite{Ko2024}, \cite{KLSS}, \cite{MA}, and \cite{MOA}.
Thus, our strategy is to explicitly calculate the isomonodromic 2-form by applying the theory of apparent singularities.

\subsection{Motivation}

We can understand the isomonodromic deformation of rank 2 Fuchsian equations with regular singular points at $t_1, \ldots, t_{n-1}, \infty$ from an algebro-geometric point of view.
First, we recall the algebro-geometric description of the isomonodromic deformation due to Inaba--Iwasaki--Saito \cite{IIS, IIS2} and Inaba \cite{Ina}.

Let $T_n$ be the moduli space of pairwise distinct points on the Riemann sphere $\mathbb{P}^1$, 
normalized by M\"obius transformations:
\begin{equation}\label{Def_Tn_Intro}
T_n = \left\{ \mathbf{t} = (t_1, \ldots, t_n) 
\,\middle|\,
\begin{array}{l}
t_i \in \mathbb{C} \quad (1 \leq i \leq n-1), \\
t_{n-2}=0, \quad t_{n-1}=1, \quad t_n = \infty, \\
t_{i_1} \neq t_{i_2} \quad (i_1 \neq i_2)
\end{array}
\right\}.
\end{equation}
This space serves as the domain of independent variables for the Garnier system.
For $\mathbf{t} \in T_n$, let $D(\mathbf{t}) = \sum_{i=1}^n [t_i : 1]$ be an effective divisor on $\mathbb{P}^1$.
We view a rank 2 Fuchsian equation with regular singular points at $t_1, \ldots, t_n$ as a pair $(E, \nabla)$ consisting of a rank 2 vector bundle $E$ over $\mathbb{P}^1$ and a connection
$$
\nabla \colon E \longrightarrow E \otimes \Omega_{\mathbb{P}^1}^1(D(\mathbf{t})).
$$
The eigenvalues of the residue matrix of $\nabla$ at $t_i$ are given as in \eqref{Riemann_Sch_Intro}.
By \eqref{Fuchs_rel_Intro}, we have $\deg(E) = -1$.
Let $l^{(i)} \subset E|_{t_i}$ be the one-dimensional eigenspace of the residue matrix of $\nabla$ at $t_i$ associated with the eigenvalue $\kappa_i$, where we set $\kappa_n := \theta_2$.
Inaba--Iwasaki--Saito \cite{IIS} and Inaba \cite{Ina} studied such tuples $(E, \nabla, \{ l^{(i)} \})$, which are called \textit{quasi-parabolic connections}.

If we fix a tuple of rational numbers $\boldsymbol{\alpha} = (\alpha_1, \ldots, \alpha_{2n})$ with $0 \leq \alpha_1 < \cdots < \alpha_{2n} < 1$, the tuple $(E, \nabla, \{ l^{(i)} \})$ equipped with $\boldsymbol{\alpha}$ is called a \textit{parabolic connection}.
In \cite[Definition 2.4]{IIS} and \cite[Definition 2.1]{Ina}, the notion of $\boldsymbol{\alpha}$-stability for parabolic connections was introduced.
Through their works \cite{IIS, Ina}, we obtain the moduli space $\mathcal{M}^{\boldsymbol{\alpha}}_n(\boldsymbol{\kappa}, \theta_1, \theta_2)$ of $\boldsymbol{\alpha}$-stable parabolic connections over $T_n$:
$$
\pi_{T_n} \colon \mathcal{M}^{\boldsymbol{\alpha}}_n(\boldsymbol{\kappa}, \theta_1, \theta_2) \longrightarrow T_n,
$$
which is smooth and quasi-projective over $T_n$.
In our setting, the fiber dimension is $2(n-3)$, which corresponds to the number of parameters $q_j$ and $\eta_j$ in \eqref{GarnierSystem_Intro}.

The isomonodromic deformation of rank 2 Fuchsian equations with regular singular points at $t_1, \ldots, t_n$ can then be interpreted as a splitting
\begin{equation}\label{Split_IMD_Intro}
T_{T_n, \pi_{T_n}(\mathbf{x})} \longrightarrow T_{\mathcal{M}^{\boldsymbol{\alpha}}_n(\boldsymbol{\kappa}, \theta_1, \theta_2), \mathbf{x}}
\end{equation}
of the differential
$$
d\pi_{T_n} \colon T_{\mathcal{M}^{\boldsymbol{\alpha}}_n(\boldsymbol{\kappa}, \theta_1, \theta_2), \mathbf{x}} \longrightarrow T_{T_n, \pi_{T_n}(\mathbf{x})}
$$
at a closed point $\mathbf{x} \in \mathcal{M}^{\boldsymbol{\alpha}}_n(\boldsymbol{\kappa}, \theta_1, \theta_2)$.
Indeed, Inaba introduced the notion of horizontal lifts in the proof of \cite[Proposition 8.1]{Ina}, which precisely defines the splitting \eqref{Split_IMD_Intro}.

The tangent spaces in \eqref{Split_IMD_Intro} can be characterized via deformation theory.
For instance, the tangent space $T_{T_n, \pi_{T_n}(\mathbf{x})}$ is described by the Kodaira--Spencer theory for $(\mathbb{P}^1, \mathbf{t})$, yielding an isomorphism
$$
T_{T_n, \pi_{T_n}(\mathbf{x})} \cong H^1(\Theta_{\mathbb{P}^1}(-D(\mathbf{t}))),
$$
where $\Theta_{\mathbb{P}^1}$ denotes the tangent sheaf on $\mathbb{P}^1$.
Meanwhile, the tangent space $T_{\mathcal{M}^{\boldsymbol{\alpha}}_n(\boldsymbol{\kappa}, \theta_1, \theta_2), \mathbf{x}}$ is isomorphic to the hypercohomology of a certain complex (see \cite[Proposition 3.5]{Ko2022}).
As discussed in \cite[Section 6]{Hurt}, \cite{Wong}, \cite[Proposition 5.2.1]{Chen}, and \cite[Proposition 3.8]{Ko2022}, one can formulate the isomonodromic deformation (that is, the splitting \eqref{Split_IMD_Intro}) in terms of the Kodaira--Spencer class for $(\mathbb{P}^1, \mathbf{t})$ (see also \cite[Sections 2.2 and 4.1]{BHH16}, \cite[Lemmas 3.1 and 4.3]{BHH20}, and \cite[Proposition 3.5.7]{LL24}).

Our main motivation is to derive the Garnier system directly from this algebro-geometric setup.
Specifically, we address the question of whether and how the Garnier system can be derived by explicitly utilizing the Kodaira--Spencer class for $(\mathbb{P}^1, \mathbf{t})$.
It is worth noting that the algebro-geometric framework outlined above applies not only to $\mathbb{P}^1$, but also to general smooth projective curves over $\mathbb{C}$.
Therefore, our investigation is naturally linked to the generalization of the Painlev\'e equations obtained by considering isomonodromic deformations associated with deformations of higher-genus smooth projective curves.

\subsection{Result}

For integers $d$, we put 
\begin{equation}\label{Def_Nnd_Intro}
N_{n,d} := \left\{  (\nu^{(i)}_0, \nu^{(i)}_1)_{1\le i \le n}  \in \mathbb{C}^{2n} 
\middle|  d+ \sum_{i=1}^n (\nu^{(i)}_0 + \nu^{(i)}_1) =0  \right\}.
\end{equation}
The condition
$d+ \sum_{i=1}^n (\nu^{(i)}_0 + \nu^{(i)}_1) =0 $ 
is called the {\it Fuchs relation}.
Now we fix $d = -1$, which corresponds to the Fuchs relation \eqref{Fuchs_rel_Intro}.
By this condition, we can describe the notion of apparent singularities easily.

For $\boldsymbol{t} \in T_n$ and 
$\bnu\in N_{n,d}$,
let $(E, \nabla, \{ l^{(i)}\})$
be a $(\bt , \bnu)$-quasi-parabolic connection over $\mathbb{P}^1$.
That is, $E$ is a rank 2 vector bundle of degree $d$,
and $\nabla \colon E \rightarrow E \otimes \Omega^1_{\mathbb{P}^1}(D(\bt))$ 
is a connection such that the eigenvalues of the residue matrix at $t_i$ are
as follows:
\begin{equation}\label{Table_Nu_Intro}
\begin{pmatrix}
 x=t_1 & \ldots & x=t_{n-3} & x=t_{n-2}(=0) & x=t_{n-1} (=1) & x = \infty \\ 
 \nu^{(1)}_0& \ldots & \nu^{(n-3)}_0  &\nu^{(n-2)}_0 & \nu^{(n-1)}_0 &  \nu^{(n)}_0 \\
 \nu^{(1)}_1& \ldots & \nu^{(n-3)}_1  &\nu^{(n-2)}_1 & \nu^{(n-1)}_1 &  \nu^{(n)}_1
\end{pmatrix}.
\end{equation}
For each $i$ ($1\leq i \leq n$), $l^{(i)}$ is (a one-dimensional subspace of)
the eigenspace 
of the residue matrix of $\nabla$ at $t_i$
associated with $\nu^{(i)}_1$.
The precise definition of 
a $(\bt , \bnu)$-quasi-parabolic connection is in Definition \ref{DefParaConn} below.

Next, we introduce our moduli space.
Assuming that $(E, \nabla, \{ l^{(i)} \})$ is irreducible and $\dim_{\mathbb{C}} H^1(\mathbb{P}^1, E) = 0$, 
we can define the apparent singularities of $(E, \nabla, \{ l^{(i)} \})$ (Definition \ref{2023_8_22_13_40}).
These apparent singularities form points $[q_j : 1]$ ($1 \leq j \leq n-3$) on $\mathbb{P}^1$.
Let $B = \sum_{j=1}^{n-3} [q_j : 1]$ be the effective divisor of degree $\deg(B) = n-3$ 
defined as the sum of all apparent singularities (see \eqref{Def_Div_B}).
We consider the moduli space:
$$
\mathcal{M}^{\mathrm{irr}}_{n}(\boldsymbol{\nu})^0 
= \left\{ 
(\mathbf{t}, E, \nabla, \{ l^{(i)} \}) 
\,\middle|\, 
\begin{array}{l}
\mathbf{t} = (t_1, \ldots, t_n) \in T_n, \\
(E, \nabla, \{ l^{(i)} \}) \text{ is an irreducible rank 2 }\\
(\mathbf{t}, \boldsymbol{\nu})\text{-quasi-parabolic connection over } \mathbb{P}^1 \text{ satisfying} \\
\begin{array}{l}
\text{(i) } \dim_{\mathbb{C}} H^1(\mathbb{P}^1, E) = 0, \\
\text{(ii) } B \text{ is reduced, and} \\
\text{(iii) } \operatorname{Supp}(B) \cap \operatorname{Supp}(D(\mathbf{t})) = \emptyset
\end{array}
\end{array}
\right\} \Bigg/ \sim.
$$
Note that if $(\mathbf{t}, E, \nabla, \{ l^{(i)} \})$ is irreducible, it is $\boldsymbol{\alpha}$-stable (in the sense of \cite{Ina}) for any choice of $\boldsymbol{\alpha}$.
Thus, the moduli space $\mathcal{M}^{\mathrm{irr}}_{n}(\boldsymbol{\nu})^0$ is constructed as a Zariski open subset of the moduli space of $\boldsymbol{\alpha}$-stable $(\mathbf{t}, \boldsymbol{\nu})$-parabolic connections over $T_n$ established in \cite{Ina}.

We now discuss the companion normal form 
for elements $(\mathbf{t}, E, \nabla, \{ l^{(i)} \}) \in \mathcal{M}^{\mathrm{irr}}_{n}(\boldsymbol{\nu})^0$.
By the theory of apparent singularities discussed in Section \ref{SubSect:AppGL2}, we have a canonical inclusion
$$
\mathcal{O}_{\mathbb{P}^1} \oplus (\Omega^1_{\mathbb{P}^1}(D(\mathbf{t})))^{-1} \longrightarrow E.
$$
Via this inclusion, the connection $\nabla$ on $E$ induces a connection
$$
\nabla' \colon \mathcal{O}_{\mathbb{P}^1} \oplus (\Omega^1_{\mathbb{P}^1}(D(\mathbf{t})))^{-1} \longrightarrow \left( \mathcal{O}_{\mathbb{P}^1} \oplus (\Omega^1_{\mathbb{P}^1}(D(\mathbf{t})))^{-1} \right) \otimes \Omega^1_{\mathbb{P}^1}(D(\mathbf{t}) + B).
$$
Note that $\nabla'$ has simple (logarithmic) poles along $D(\mathbf{t}) + B$.

Set $U_0' := \mathbb{P}^1 \setminus \{ [1 : 0] \}$, and let $x$ be the standard coordinate on $U_0'$ 
given by $[a : b] \mapsto a/b$.
We choose a local trivialization
$$
(\Omega^1_{\mathbb{P}^1}(D(\mathbf{t})))^{-1} \big|_{U_0'} \cong \mathcal{O}_{U_0'}
$$
spanned by $\frac{\mathrm{d}x}{T(x)} \in \Gamma(U_0', \Omega^1_{\mathbb{P}^1}(D(\mathbf{t})))$, where $T(x) = \prod_{i=1}^{n-1} (x - t_i)$.
Let $\Omega_0'$ be the connection matrix of $\nabla'$ on $U_0'$ with respect to this trivialization.
Then there exist an automorphism of $\mathcal{O}_{\mathbb{P}^1} \oplus (\Omega^1_{\mathbb{P}^1}(D(\mathbf{t})))^{-1}$ and constants $\zeta_1, \ldots, \zeta_{n-3} \in \mathbb{C}$ such that $\Omega_0'$ is transformed into the matrix form
\begin{equation}\label{Def_CNF_Intro}
\Omega_0' = \begin{pmatrix} 0 & \beta_0(x) \\ \gamma_0(x) & \delta_0(x) \end{pmatrix} \mathrm{d}x,
\end{equation}
where
\begin{equation}\label{BetaGammaDelta_Intro}
\left\{
\begin{aligned}
\beta_0(x) &= \sum_{i=1}^{n-1} \frac{-\nu_0^{(i)} \nu_1^{(i)} T'(t_i)}{x - t_i} + \sum_{j=1}^{n-3} \frac{\zeta_j}{x - q_j} + \tilde{C}(x) - (\nu_0^{(n)} \nu_1^{(n)}) x^{n-3}, \\
\gamma_0(x) &= \frac{1}{T(x)}, \\
\delta_0(x) &= \sum_{i=1}^{n-1} \frac{\nu_0^{(i)} + \nu_1^{(i)}}{x - t_i} + \sum_{j=1}^{n-3} \frac{1}{x - q_j}.
\end{aligned}
\right.
\end{equation}
Here, $\tilde{C}(x)$ is a polynomial in $x$ with $\deg(\tilde{C}(x)) \leq n-4$.
The polynomial $\tilde{C}(x)$ is uniquely determined by the condition that each $q_j$ ($1 \leq j \leq n-3$) is an apparent singularity, which is equivalent to the system of equations:
\begin{equation}\label{Cond_App_Intro}
\left. \left( \beta_0(x) - \zeta_j \delta_0(x) - \frac{\zeta_j^2}{T(x)} \right) \right|_{x = q_j} = 0 \quad \text{for } j = 1, 2, \ldots, n-3.
\end{equation}
We call \eqref{Def_CNF_Intro} the \textit{companion normal form} (for a detailed treatment, see Section \ref{Sect_CNF} below).

We are now ready to state our main theorem.
Let $\mathcal{M}_{\mathrm{App}}$ be the space parameterizing the positions of apparent singularities along with the accessory parameters $q_j$ and $\zeta_j$:
$$
\mathcal{M}_{\mathrm{App}} = \left\{ 
\begin{array}{l}
(\{ (q_j, \zeta_j) \}_{1 \leq j \leq n-3}, (t_i)_{1 \leq i \leq n-3}) \\
\in \mathrm{Sym}^{n-3}(\mathbb{C}^2) \times \mathbb{C}^{n-3}
\end{array}
\,\middle|\,
\begin{array}{l}
q_{j_1} \neq q_{j_2} \quad (j_1 \neq j_2), \\
t_{i_1} \neq t_{i_2} \quad (i_1 \neq i_2), \\
t_i \neq 0, 1, \quad \text{and } q_j \neq 0, 1, t_i
\end{array}
\right\}.
$$
Assigning the apparent singularities and the accessory parameters $\zeta_j$ ($1 \leq j \leq n-3$) defined in \eqref{BetaGammaDelta_Intro} yields a birational morphism
$$
f_{\mathrm{App}} \colon \mathcal{M}^{\mathrm{irr}}_{n}(\boldsymbol{\nu})^0 \longrightarrow \mathcal{M}_{\mathrm{App}}
$$
over $T_n$.

\begin{Thm}\label{MainTheorem_Intro} \it
Let $\mathbf{x} = (\mathbf{t}, E, \nabla, \{ l^{(i)} \})$ be a closed point on $\mathcal{M}^{\mathrm{irr}}_{n}(\boldsymbol{\nu})^0$.
We define variables $\eta_j$ and rational Hamiltonians $K_{t_i}$ on $\mathcal{M}_{\mathrm{App}}$ by
\begin{equation}\label{Eta_K_Intro}
\begin{aligned}
\eta_j &= -\zeta_j \gamma_0(q_j) && (j = 1, 2, \ldots, n-3), \\
K_{t_i} &= \mathrm{res}_{x=t_i} \left( \beta_0(x) \gamma_0(x) \right) && (i = 1, 2, \ldots, n-3),
\end{aligned}
\end{equation}
where $\beta_0, \gamma_0$, and $\delta_0$ are the entries of the connection matrix in \eqref{Def_CNF_Intro}.
Furthermore, we define a splitting of the differential of the projection $\mathcal{M}_{\mathrm{App}} \to T_n$ by
\begin{equation}\label{Splitting_MainThm_Intro}
\begin{aligned}
T_{T_n, \pi_{T_n}(\mathbf{x})} &\longrightarrow T_{\mathcal{M}_{\mathrm{App}}, f_{\mathrm{App}}(\mathbf{x})}, \\
\frac{\partial}{\partial t_i} &\longmapsto \frac{\partial}{\partial t_i} + \sum_{j=1}^{n-3} \left( \frac{\partial K_{t_i}}{\partial \eta_j} \frac{\partial}{\partial q_j} - \frac{\partial K_{t_i}}{\partial q_j} \frac{\partial}{\partial \eta_j} \right).
\end{aligned}
\end{equation}
Then, this splitting coincides with the splitting induced by \eqref{Split_IMD_Intro} via the birational morphism $f_{\mathrm{App}}$.
\end{Thm}

When the parameter identification in Table \eqref{Table_Nu_Intro} matches that in Table \eqref{Riemann_Sch_Intro}, 
one can verify that $K_{t_i}$ in \eqref{Eta_K_Intro} coincides with Okamoto's Hamiltonian $K_i$ 
in \eqref{GarnierSystem_Hamil_Intro} by evaluating the apparent singularity condition \eqref{Cond_App_Intro}.
Consequently, the splitting \eqref{Splitting_MainThm_Intro} 
precisely recovers the Hamiltonian vector fields of the Garnier system \eqref{GarnierSystem_Intro}.
Therefore, Theorem \ref{MainTheorem_Intro} accomplishes our primary goal of providing a direct, 
algebro-geometric derivation of the Garnier system.

The strategy for proving Theorem \ref{MainTheorem_Intro} is outlined as follows.
First, we intrinsically define the isomonodromic 2-form by utilizing the deformation theory of quasi-parabolic connections developed in \cite{Ina} and \cite{Ko2022}.
Second, following the approach in \cite{KLSS}, we construct a universal family of quasi-parabolic connections parametrized by $\mathcal{M}_{\mathrm{App}}$ using the companion normal form \eqref{Def_CNF_Intro}.
Third, we compute the infinitesimal deformations of quasi-parabolic connections associated with this universal family, and subsequently calculate the isomonodromic 2-form in terms of these deformations.
The variables $\eta_j$ and the rational functions $K_{t_i}$ in \eqref{Eta_K_Intro} naturally arise during this computation of the isomonodromic 2-form.

\begin{Rem}
We should note that the result in Theorem \ref{MainTheorem_Intro} is not entirely new in itself.
The underlying concept of calculating the isomonodromic 2-form via the theory of apparent singularities already appeared in \cite{DM07}.
The novelty of the present paper lies in describing this isomonodromic 2-form by using the deformation theory of quasi-parabolic connections developed in \cite{IIS}, \cite{Ina}, and \cite{Ko2022}.
By contrast, \cite{DM07} describes the isomonodromic 2-form via the residue-trace formula established in \cite{Krich02}.
The primary advantage of employing the deformation theory of quasi-parabolic connections is that it directly connects with the Kodaira--Spencer theory for $(\mathbb{P}^1, D(\mathbf{t}))$.
In contrast to the case of pointed projective lines, explicit descriptions of isomonodromic deformations for curves of genus $g \geq 1$ remain relatively limited.
Since deformations of curves of genus $g \geq 1$ are naturally described via Kodaira--Spencer theory, the framework developed in this paper is expected to be applicable to the study of isomonodromic deformations for higher-genus curves.
\end{Rem}

The organization of this paper is as follows. 
In Section \ref{Sect_Moduli_IMD}, we introduce the isomonodromic 2-form.
For this purpose, we first recall the moduli space of quasi-parabolic connections constructed by Inaba--Iwasaki--Saito \cite{IIS} and Inaba \cite{Ina} in Section \ref{SubSect_Moduli}.
Next, in Section \ref{SS d t s of m by c c}, we describe the infinitesimal deformations of quasi-parabolic connections, followed by the relative symplectic form in Section \ref{Subsect_R_Symp}.
Finally, in Section \ref{SS IMD by c c}, we formulate isomonodromic deformations and introduce the isomonodromic 2-form.

In Section \ref{Sect_Apparent_S}, following \cite{KLSS}, we construct a universal family of quasi-parabolic connections parametrized by $\mathcal{M}_{\mathrm{App}}$.
We begin by defining the apparent singularities in Section \ref{SubSect:AppGL2}.
Then, to construct the universal family, we recall the companion normal form from \cite{KLSS} in Section \ref{Sect_CNF}.
In Section \ref{SubSect_Univ_F}, we explicitly construct the universal family.

In Section \ref{Sect_Calcu_ID}, we compute the infinitesimal deformations 
of quasi-parabolic connections associated with this universal family 
and calculate the isomonodromic 2-form.
Specifically, we calculate the Kodaira--Spencer map in Section \ref{SubSect_KSmap} and the infinitesimal deformations of quasi-parabolic connections in Section \ref{SubSect_Var_Enabla}.
In Section \ref{SubSect_IMD2form}, we express the isomonodromic 2-form in terms of these deformations, which completes the proof of our main theorem (Theorem \ref{MainTheorem_Intro}).

In Section \ref{Sect_Garnier_Systems}, 
we verify that $K_{t_i}$ in \eqref{Eta_K_Intro} coincides with $K_i$ in \eqref{GarnierSystem_Hamil_Intro} 
under the parameter identification between Table \eqref{Table_Nu_Intro} and Table \eqref{Riemann_Sch_Intro}.
Prior to this verification, we examine the Painlev\'e VI case in Section \ref{SubSect_PainleveVI}.
In Section \ref{SubSect_GarnierSystem}, we compute the companion normal form in the Garnier case.
Finally, in Section \ref{Sect_Cal_Hamil_Gar}, we derive the Hamiltonians for the Garnier system.

\subsection*{Acknowledgments}
The author is supported by Japan Society for the Promotion of Science KAKENHI 
Grant Numbers 22H00094 and 24K06674.

\subsection*{Disclosure of AI use}
The author used Gemini (Google) solely for language refinement and proofreading 
during the writing of this manuscript. 
All scientific calculations, proofs, and conclusions are the original work of the author, 
who takes full responsibility for the final text.

\section{Moduli space of connections 
and isomonodromic deformation}\label{Sect_Moduli_IMD}

In this section, we review the fundamental results from \cite{IIS}, \cite{Ina}, and \cite{Ko2022} 
required for our paper.
In particular, we discuss the moduli spaces of connections, the description of their tangent spaces, 
and their algebraic symplectic structures.
We note that while our discussion is restricted to rank 2 connections on the projective line $\mathbb{P}^1$, 
the arguments developed here naturally extend to general rank $r$ connections 
on any smooth projective curve over $\mathbb{C}$.

\subsection{Moduli space of rank 2 quasi-parabolic connections}\label{SubSect_Moduli}
Let $\mathbb{P}^1$ be the projective line over $\mathbb{C}$.
For a positive integer $n$ with $n\geq 4$,
let $T_n$ be the space of pairwise distinct points on $\mathbb{P}^1$
normalized by M\"ebius transformations defined in \eqref{Def_Tn_Intro}.
For integers $d$, 
let $N_{n,d}$ be the space of $2n$-tuple of complex numbers with 
the Fuchs relation defined in \eqref{Def_Nnd_Intro}.
Take members $\bt= (t_1,\ldots,t_n) \in T_n$ 
and $\bnu=( \nu^{(i)}_0,\nu^{(i)}_1)_{1\le i \le n} 
\in N_{n,d}$.
We define an effective divisor $D(\bt)$ on $\mathbb{P}^1$ by
$$
D(\bt) = [t_1:1] + \cdots + [t_{n-1}:1] + [t_n:1].
$$
Here $[t_n :1] = [\infty:1]$ means $[1:0] \in \mathbb{P}^1$.

\begin{Def}\label{DefParaConn}
We say $(E,\nabla, \{ l_*^{(i)} \}_{1\le i\le n})$ is a \textit{rank $2$
$(\bt , \bnu)$-quasi-parabolic connection 
over $\mathbb{P}^1$} if 
\begin{itemize}
\item[(1)] $E$ is a rank $2$ algebraic vector bundle on $\mathbb{P}^1$,
\item[(2)] $\nabla \colon E \ra E \otimes
 \Omega^1_{\mathbb{P}^1}(D(\bt))$ is a connection, 
that is, $\nabla$ is a homomorphism of sheaves 
satisfying $\nabla(fa)=a \otimes df + f \nabla(a)$ for $f \in \cO_{\mathbb{P}^1}$ and $a \in E$, and 
\item[(3)] for each $t_i$ ($1\leq i \leq n$), $l_*^{(i)}$ is a filtration 
$E|_{[t_i:1]} = l_0^{(i)} \supset l_1^{(i)} 
\supset  l_2^{(i)}=0$ such that $\dim (l_j^{(i)}/l_{j+1}^{(i)})=1$
and $(\res_{[t_i:1]}(\nabla)-\nu^{(i)}_j 
\mathrm{id}_{E|_{[t_i:1]}}) (l^{(i)}_j) \subset l_{j+1}^{(i)}$ 
for $j=0,1$.
\end{itemize}
\end{Def}

The filtration $l_*^{(i)}$ ($1\le i \le n $) is said
to be a \textit{quasi-parabolic structure} on the vector bundle $E$.

\begin{Rem}
Since we have
\begin{equation*}
\deg E = \deg (\det(E)) = -\sum^n_{i=1} \res_{[t_i:1]} (\nabla_{\det (E)}) 
= - \sum^n_{i=1} (\nu_0^{(i)} +\nu_1^{(i)} )=d,
\end{equation*}
the degrees of the vector bundles are fixed.
\end{Rem}

We say a rank $2$
$(\bt , \bnu)$-quasi-parabolic connection
$(E,\nabla, \{ l_*^{(i)} \}_{1\le i\le n})$
is {\it reducible} if there is a non-trivial subbundle
$0 \neq F \subsetneq E$ such that 
$\nabla (F) \subset
F \otimes \Omega^1_{\mathbb{P}^1} (D(\bt))$.
We say 
$(E,\nabla, \{ l_*^{(i)} \}_{1\le i\le n})$
is {\it irreducible} if it is not reducible.
We fix $\bnu \in N_{n, d} $.
Let $\mathcal{M}^{\rm irr}_{n}(\boldsymbol{\nu}) $ be the moduli space of 
irreducible rank $2$ $(\bt,\bnu)$-quasi-parabolic connections over $\mathbb{P}^1$:
$$
\mathcal{M}^{\rm irr}_{n}(\boldsymbol{\nu}) 
= \left. \left\{  (\boldsymbol{t},E, \nabla, \{ l^{(i)}_j\})
\ \middle| \ 
\begin{array}{l}
\boldsymbol{t} = (t_1,\ldots,t_n) \in T_n \\
\text{$(E, \nabla, \{ l^{(i)}_j\})$ is an irreducible rank $2$}\\
\text{$(\bt , \bnu)$-quasi-parabolic connection over $\mathbb{P}^1$} 
\end{array}
\right\}  \right/ \sim .
$$
If we take $\boldsymbol{\alpha}=(\alpha_1,\ldots,\alpha_{2n})$
such that $0\leq \alpha_1<\cdots<\alpha_{2n}<1$,
we say that $(E,\nabla, \{ l_j^{(i)} \} )$ with $\boldsymbol{\alpha}$
is a parabolic connection. 
The notion of $\boldsymbol{\alpha}$-stability for parabolic connections 
has been introduced 
by Inaba
in \cite[Definition 2.1]{Ina}.
The moduli scheme of 
$\boldsymbol{\alpha}$-stable parabolic connections of rank $r$ and 
of degree $d$ has been constructed in \cite[Theorem 2.2]{Ina}. 
Note that 
irreducible quasi-parabolic connections are $\boldsymbol{\alpha}$-stable 
for any $\boldsymbol{\alpha}$ automatically. 
In the present paper, we consider only irreducible quasi-parabolic connections. 
Our moduli space $\mathcal{M}^{\rm irr}_{n}(\boldsymbol{\nu}) $
is a Zariski open subset of the moduli space in \cite[Theorem 2.2]{Ina} over 
$T_n \times \{ \boldsymbol{\nu}\}$.
By \cite[Theorem 2.2]{Ina} 
the natural morphism 
$$
\begin{aligned}
\pi_{T_n} \colon \mathcal{M}^{\rm irr}_{n}(\boldsymbol{\nu}) &\longrightarrow T_n \\
(\boldsymbol{t},E, \nabla, \{ l^{(i)}_j\})
&\longmapsto \boldsymbol{t}
\end{aligned}
$$
is smooth and quasi-projective. 
The dimension of fibers of $\pi_{T_n}$ is $2(n-3)$.
We have 
$$
\dim (\mathcal{M}^{\rm irr}_{n}(\boldsymbol{\nu}))
= 3(n-3),
$$
since $\dim (T_n) =n-3$.

\subsection{Description of tangent space of 
$\mathcal{M}^{\rm irr}_{n}(\boldsymbol{\nu})$}\label{SS d t s of m by c c}

To describe infinitesimal deformations of a pair of a vector bundle and the underlying curve,
we will introduce the notion of Atiyah algebra. 
We will discuss it only for the $\mathbb{P}^1$ case. 
For general curves, see \cite[Section 3.1]{Ko2022} for example.
Let $\cD_1$ be the sheaf of differential operators of degree $\le 1$ over $\mathbb{P}^1$.
That is, for an affine open subset $U \subset \mathbb{P}^1$,
$$
\begin{aligned}
\cD_1 (U) =
\left\{ s \in \mathcal{E}nd_{\mathbb{C}}(E)(U)
\ \middle|\ 
\begin{array}{l}
r \cdot s - s \cdot r \in \mathcal{E}nd(E)(U)\\
\text{for any $r \in \mathcal{O}_{\mathbb{P}^1}(U)$} 
\end{array}
\right\}.
\end{aligned}
$$
Here we denote $\mathcal{E}nd_{\mathcal{O}_{\mathbb{P}^1}}(E)$
by $\mathcal{E}nd(E)$.
Let $\mathrm{symb}_1$ 
be the composition 
\[
\cD_1 
\longrightarrow \cD_1/\mathcal{E}nd(E)
\xrightarrow{\ =\ }
\mathcal{E}nd (E) \otimes \Theta_{\mathbb{P}^1}.
\]
When the image of $v \in \cD_1 $ under $\mathrm{symb}_1$ is nonzero, 
we say that $v$ is the {\it differential operator $v$ of degree $1$}
and that the image $\mathrm{symb}_1(v)$ is the {\it symbol} of $v$.
We define the \textit{Atiyah algebra} of $E$ as
\begin{equation*}
\cA_E = \{ \partial \in \cD_1 \mid  \mathrm{symb}_1(\partial) 
\in  \mathrm{id}_E\otimes \Theta_{\mathbb{P}^1}
 \subset \cE nd(E) \otimes \Theta_{\mathbb{P}^1} \}.
\end{equation*}
We have inclusions $ \mathcal{E}nd (E) \subset \cA_E \subset \cD_1$ 
and a short exact sequence
\begin{equation*}\label{ES Atiyah}
0\lra \cE nd (E) \lra \cA_E \xrightarrow{\mathrm{symb}_1} \Theta_{\mathbb{P}^1}
 \lra 0.
\end{equation*}
Fix a positive integer $n$.
Let $D={\rm pt}_1+\cdots+{\rm pt}_n$ be an effective divisor of $\mathbb{P}^1$, 
where ${\rm pt}_1 ,\ldots ,{\rm pt}_n$ are distinct points on $\mathbb{P}^1$.
We put $\cA_E(D):=\mathrm{symb}_1^{-1} (\Theta_{\mathbb{P}^1}(-D))$.
Then we have the following exact sequence
\begin{equation*}
0\lra \cE nd (E) \lra \cA_E(D) \xrightarrow{\mathrm{symb}_1} \Theta_{\mathbb{P}^1}(-D) \lra 0.
\end{equation*}

For a connection $\nabla \colon E \rightarrow E \otimes \Omega^1_{\mathbb{P}^1}(D)$,
we define a splitting 
\begin{equation}\label{spritting nabla}
\iota (\nabla) \colon \Theta_{\mathbb{P}^1}(-D) \lra \cA_E(D)
\end{equation}
by
$(\iota (\nabla) (v)) (u) = \langle v, \nabla (u) \rangle \in E$
for $v \in \Theta_{\mathbb{P}^1}(-D)$ and $u \in E$.
The splitting $\iota(\nabla)$ is locally described as follows.
Let $U$ be an affine open subset of $\mathbb{P}^1$ 
where we have a trivialization $E|_{U} \cong \cO_U^{\oplus r}$. 
We denote by $Af^{-1} df$ a connection matrix of $\nabla$ on $U$, 
where $f$ is a local defining equation of ${\rm pt}_i$ and $A \in M_r (\cO_U)$. 
For an element $g\frac{\partial}{\partial f} \in \Theta_{\mathbb{P}^1}(-D)(U)$,
we have an equality $\iota (\nabla)(g\frac{\partial}{\partial f}) = 
g \left( \frac{\partial}{\partial f}  +   A f^{-1} \right) \in \cA_E(D)(U)$.
By using \eqref{spritting nabla}, we define $\eta_{\nabla}$ by
\begin{equation}\label{defETA}
\begin{aligned}
\eta_{\nabla} \colon \cA_E(D) &\longrightarrow \mathcal{E}nd (E) \\ 
s &\longmapsto s- \iota( \nabla) \circ \mathrm{symb}_1 (s).
\end{aligned}
\end{equation}

We discuss a description of a tangent space of 
$\mathcal{M}^{\rm irr}_{n}(\boldsymbol{\nu})$ 
in terms of the hypercohomology of a certain complex
as in \cite[Section 3.2]{Ko2022}.
Let 
$\mathbf{x} = (\boldsymbol{t},E, \nabla, \{ l^{(i)}_j\})$ 
be a closed point on the moduli space 
$\mathcal{M}^{\rm irr}_{n}(\boldsymbol{\nu})$.
We put
\begin{equation*}
\begin{aligned}
&\cG^0_{\mathbf{x}} := \left\{  s \in \cA_{E}(D(\bt)) \ 
\middle|\ s |_{[t_i:1]} (l^{(i)}_j) 
\subset l^{(i)}_j  \text{ for any $i,j$} \right\} \\
&\cG^1_{\mathbf{x}} :=  \left\{  s \in  \cE nd (E)
\otimes \Omega^1_{\mathbb{P}^1}(D(\bt))\  
\middle| \  \res_{[t_i:1]} (s) (l^{(i)}_j) 
\subset l^{(i)}_{j+1} \text{ for any $i,j$}  \right\}.
\end{aligned}
\end{equation*}
Here note that   
$s |_{[t_i:1]} (l^{(i)}_j)$ 
is well-defined for $s \in \cA_{E}(D(\bt))$ 
(see \cite[Section 3.4]{Ko2022}).
We define a complex $\cG^{\bullet}_{\mathbf{x}}$ by
\begin{equation*}
\begin{aligned}
\nabla_{\cG^{\bullet}_{\mathbf{x}}} \colon \cG^0_{\mathbf{x}} &\lra \cG^1_{\mathbf{x}}; \\
 s &\longmapsto  
 \nabla \circ \eta_{\nabla}(s)
- \left( \eta_{\nabla}(s) \otimes 1\right)
 \circ \nabla.
 \end{aligned}
\end{equation*}
Here $\eta_{\nabla}$ is defined in \eqref{defETA}.
There exists another description 
of $\nabla_{\cG^{\bullet}_{\mathbf{x}}}$ by using Lie derivative 
(see \cite[Definition 3.3 and Lemma 3.4]{Ko2022}).

\begin{Prop}[{\cite[Proposition 3.5]{Ko2022}}]\label{Prop d t s of m by c c_G}
\textit{
Let $\mathbf{x}=(\boldsymbol{t},E, \nabla, \{ l^{(i)}_j\})$ 
be a closed point on the moduli space $\mathcal{M}^{\rm irr}_{n}(\boldsymbol{\nu})$.
Let $T_{\mathcal{M}^{\rm irr}_{n}(\boldsymbol{\nu}),\mathbf{x}}$
be the tangent space of $\mathcal{M}^{\rm irr}_{n}(\boldsymbol{\nu})$ at $\mathbf{x}$.
There exists a canonical isomorphism 
\begin{equation*}
T_{\mathcal{M}^{\rm irr}_{n}(\boldsymbol{\nu}),\mathbf{x}}
\xrightarrow{\, \sim \, } \mathbb{H}^1(\mathbb{P}^1, \cG^{\bullet}_{\mathbf{x}}).
\end{equation*}
}
\end{Prop}

Take a tangent vector
$v \in T_{\mathcal{M}^{\rm irr}_{n}(\boldsymbol{\nu}),\mathbf{x}}$.
By Proposition \ref{Prop d t s of m by c c_G},
for $v$, we have an element 
$$
[(\{ u_{\alpha \beta} (v) \} , \{ v_{\alpha} (v) \} )] 
\in \mathbb{H}^1(\mathbb{P}^1,\cG^{\bullet}_{\mathbf{x}}),
$$
where $u_{\alpha \beta}(v) \in \cG^0_{\mathbf{x}}|_{U_{\alpha\beta}}$ 
and $v_{\alpha} (v) \in \cG^1_{\mathbf{x}}|_{U_{\alpha}}$ such that 
$$
\begin{aligned}
&u_{\beta\gamma}(v) - u_{\alpha\gamma} (v)+ u_{\alpha\beta}(v) =0 \quad  
\text{and} \\
& \nabla \circ 
\eta_{\nabla}(u_{\alpha\beta} (v)) -  
(\eta_{\nabla} (u_{\alpha\beta} (v)  )  \otimes 1 )\circ \nabla
= v_{\beta}(v) -v_{\alpha}(v).
\end{aligned}
$$
Here $\{ U_{\alpha} \}_{\alpha}$ is an affine open covering 
$\mathbb{P}^1 = \bigcup_{\alpha} U_{\alpha}$ such that 
we have $\bar{\phi}_{\alpha} \colon  E|_{U_{\alpha}} 
\xrightarrow{\sim} \cO^{\oplus r}_{U_{\alpha}}$ for any $\alpha$,
$\sharp\{ i \mid [t_i:1]  \cap U_{\alpha} \neq \emptyset \} \le 1$ for any $\alpha$ and 
$\sharp\{ \alpha \mid [t_i:1]  \cap U_{\alpha} \neq \emptyset \} \le 1$ for any $i$.
We set $U_{\alpha\beta} := U_{\alpha} \cap U_{\beta}$ for any $\alpha,\beta$.

Let $M$ be an affine open subset of $\mathcal{M}^{\rm irr}_{n}(\boldsymbol{\nu})$
such that $\mathbf{x} \in M$.
We assume that we have a universal family 
$( \tilde \bt, \tilde E, \tilde \nabla , \{ \tilde l^{(i)}_j \} )$
on $\mathbb{P}^1 \times M$.
Now we will recall the construction of 
$\{ u_{\alpha \beta} (v) \}$ and $\{ v_{\alpha} (v) \}$ for 
$v$ and the universal family.
(In details, see \cite[the proof of Proposition 3.5]{Ko2022}).
Put $\mathbb{C}[\epsilon]= \mathbb{C}[t]/(t^2)$.
Set $\mathbb{P}^1_{\epsilon}:=
\mathbb{P}^1 \times \mathrm{Spec}\, \mathbb{C}[\epsilon]$.
Let $\mathrm{Spec}\, \mathbb{C}[\epsilon]
 \rightarrow \mathcal{M}^{\rm irr}_{n}(\boldsymbol{\nu})$
be the morphism corresponding to $v$. 
Let  
$(\bt_{\epsilon}, E_{\epsilon},\nabla_{\epsilon}, \{ (l_{\epsilon})^{(i)}_j \}) $
be the flat family of quasi-parabolic connections on
$\mathbb{P}^1_{\epsilon}$
induced by the morphism 
$\mathrm{Spec}\, \mathbb{C}[\epsilon] \rightarrow 
\mathcal{M}^{\rm irr}_{n}(\boldsymbol{\nu})$
and the universal family on $\mathbb{P}^1 \times M$. 
Set 
$$
\begin{aligned}
&\tilde D(\tilde \bt) =  [\tilde t_1 :1] + \cdots + [\tilde t_{n-3}:1] +[0:1]+[1:1] +[1:0]  \\
&D_{\epsilon} (\bt)= [(t_1)_{\epsilon}:1]+\cdots+[(t_{n-3})_{\epsilon}:1]
+[0:1]+[1:1] +[1:0].
\end{aligned}
$$
Set $U_{\alpha}^{\epsilon}:= U_{\alpha}\times \Spec \mathbb{C}[\epsilon]$.
Let  
$\sigma_{\alpha} \colon U^{\epsilon}_{\alpha}
\rightarrow  U^{\epsilon}_{\alpha}$ 
be a $\mathbb{C}[\epsilon]$-morphism 
which is a lift of $\mathrm{id}_{U_{\alpha}}$ 
such that the pull-back of the divisor 
$ (D(\bt)\cap U_{\alpha})\times \Spec \mathbb{C}[\epsilon]$
is equal to $D_{\epsilon}(\bt)$.
If we put 
$$
d_{\alpha\beta}(v) := (\sigma_{\alpha}^*)^{-1} \circ \sigma_{\beta}^* - 1 
\colon \cO_{U_{\alpha\beta}} \ra \epsilon \otimes \cO_{U_{\alpha\beta}},
$$
then $d_{\alpha\beta}(v)$ becomes a derivation and $[\{ d_{\alpha\beta}(v) \}] 
\in H^1(\{ U_{\alpha} \}, \Theta_{\mathbb{P}^1} (-D (\bt)))$ 
gives the Kodaira--Spencer class of the $n$-pointed projective line 
$(\mathbb{P}^1,\bt)$ induced by $v$.
If we take a frame $\phi_{\alpha} \colon E_{\epsilon}|_{U_{\alpha}^{\epsilon}} 
\rightarrow \cO_{U_{\alpha}^{\epsilon}}^{\oplus r}$ such that
$\bar{\phi}_{\alpha}= \phi_{\alpha}\ (\text{mod } \epsilon)$,
then there is a composition of isomorphisms
\begin{equation*}\label{isom varphi}
\varphi_{\alpha} \colon 
E|_{U_{\alpha}} \otimes_{\mathbb{C}} \mathbb{C}[\epsilon] 
\xrightarrow{\bar{\phi}_{\alpha}\otimes 1}  
\cO^{\oplus r}_{U_{\alpha}^{\epsilon}}  
\xrightarrow{1 \otimes \sigma_{\alpha}^*} 
\cO^{\oplus r}_{U_{\alpha}^{\epsilon}} 
\xrightarrow{\phi_{\alpha}^{-1}} 
E_{\epsilon}|_{U^{\epsilon}_{\alpha}}.
\end{equation*} 
By a change of the frame of $E_{\epsilon}|_{U_{\alpha}^{\epsilon}}$ 
for each $\alpha$ such that $[t_i:1] \cap U_{\alpha} \neq \emptyset$
($1\leq i \leq n$),
we can assume that 
$$
\varphi_{\alpha} |_{t_i \times \Spec \mathbb{C}[\epsilon]} (l_j^{(i)}
\otimes_{\mathbb{C}} \mathbb{C}[\epsilon]) 
= (l_{\epsilon})_j^{(i)} 
$$
for such $\alpha$.
Then $u_{\alpha\beta} (v)$ and $v_{\alpha}(v)$ are defined as follows:
\begin{equation*}
\begin{aligned}
u_{\alpha\beta} (v) &:=  \varphi^{-1}_{\alpha} \circ \varphi_{\beta}  - \mathrm{id} \colon
E|_{U_{\alpha\beta}}  \lra \epsilon \otimes E|_{U_{\alpha\beta}} \\
v_{\alpha}(v)&:=  (\varphi_{\alpha}^{-1}\otimes \mathrm{id}) 
\circ \nabla_{\epsilon} |_{U^{\epsilon}_{\alpha}} \circ \varphi_{\alpha} 
- \nabla|_{U_{\alpha}^{\epsilon}} .
\end{aligned}
\end{equation*}

Now we will give another description of $u_{\alpha\beta} (v) $. 
By this description, we may check the symbol of $u_{\alpha\beta} (v) $
is $d_{\alpha\beta} (v) $ easily. 
Put $\bar{g}_{\alpha\beta}:= (\bar{\phi}_{\alpha}\otimes 1)(\bar{\phi}_{\beta}\otimes 1)^{-1} $ 
and
$g_{\alpha\beta}(v):= \phi_{\alpha} \phi_{\beta}^{-1}$.
We define $g'_{\alpha\beta}(v)$ and $b_{\alpha\beta}(v)$ by
\begin{equation}\label{2025_11_5_11_33}
\begin{aligned}
&\bar{g}_{\alpha\beta} (\mathrm{id} +  g'_{\alpha\beta} (v)) = 
(1 \otimes \sigma_{\alpha}^*)^{-1} g_{\alpha\beta}(v) 
(1 \otimes \sigma_{\alpha}^*)
\quad
\text{and} \\
&\bar{g}_{\alpha\beta} (\mathrm{id} + b_{\alpha\beta}(v)) = 
(1 \otimes \sigma_{\alpha}^*)^{-1} g_{\alpha\beta} (v)
(1 \otimes \sigma_{\beta}^*).
\end{aligned}
\end{equation}
Here $g'_{\alpha\beta} (v)
\in \mathrm{End}( \mathcal{O}^{\oplus r}_{U_{\alpha\beta}}, 
\epsilon \mathcal{O}^{\oplus r}_{U_{\alpha\beta}} )$ and 
$b_{\alpha\beta}(v) \colon \cO^{\oplus r}_{U_{\alpha\beta}} \ra 
\epsilon\cO^{\oplus r}_{U_{\alpha\beta}}$ 
is a differential operator of degree $\leq 1$ 
satisfying 
\begin{equation*}\label{2020.5.22.21.58}
b_{\alpha\beta}(v)(f\cdot a) = d_{\alpha\beta}(v)(f) \cdot a 
+ f \cdot  b_{\alpha\beta}(v)(a)
\end{equation*}
for $f 
\in \cO_{U_{\alpha\beta}}$ and $a \in \cO_{U_{\alpha\beta}}^{\oplus r}$.
We have 
\begin{equation}\label{2025_11_5_11_34}
b_{\alpha\beta} (v) = d_{\alpha\beta} (v) +  g'_{\alpha\beta} (v).
\end{equation}
Then we have 
\begin{equation*}
\begin{aligned}
u_{\alpha\beta}(v)  =( \bar{\phi}_{\beta} \otimes 1)^{-1} \circ
 b_{\alpha\beta}  (v) \circ ( \bar{\phi}_{\beta} \otimes 1)
\end{aligned}
\end{equation*}
and $\mathrm{symb}_1(u_{\alpha\beta}(v))
= 1\otimes d_{\alpha\beta}(v) \in \mathrm{id} \otimes 
\Theta_{\cC_M/M} (-D(\bt)_M )$.

\subsection{Relative symplectic form}\label{Subsect_R_Symp}

Now we will describe symplectic structures on fibers of 
$\pi_{T_n} \colon \mathcal{M}^{\rm irr}_{n}(\boldsymbol{\nu}) \rightarrow T_n$.
Let 
$\mathbf{x} = (\boldsymbol{t},E, \nabla, \{ l^{(i)}_j\})$ 
be a closed point on the moduli space 
$\mathcal{M}^{\rm irr}_{n}(\boldsymbol{\nu})$.
We put
\begin{equation*}
\begin{aligned}
&\cF^0_{\mathbf{x}} := \left\{  s \in \cE nd (E) \ 
\middle|\ s |_{[t_i:1]} (l^{(i)}_j) 
\subset l^{(i)}_j  \text{ for any $i,j$} \right\} \\
&\cF^1_{\mathbf{x}} :=  \left\{  s \in  \cE nd (E)
\otimes \Omega^1_{\mathbb{P}^1}(D(\bt))\  
\middle| \  \res_{[t_i:1]} (s) (l^{(i)}_j) 
\subset l^{(i)}_{j+1} \text{ for any $i,j$}  \right\}.
\end{aligned}
\end{equation*}
We define a complex $\cF^{\bullet}_{\mathbf{x}}$ by
\begin{equation*}
\begin{aligned}
\nabla_{\cF^{\bullet}_{\mathbf{x}}} \colon \cF^0_{\mathbf{x}} 
&\lra \cF^1_{\mathbf{x}}; \\
 s &\longmapsto  
 \nabla \circ s - (s \otimes 1) \circ \nabla.
 \end{aligned}
\end{equation*}

\begin{Prop}[{\cite[Lemma 6.1]{IIS}, \cite[Proof of Theorem 2.1]{Ina}}]\label{Prop d t s of m by c c}
\textit{
Let $\mathbf{x}=(\boldsymbol{t},E, \nabla, \{ l^{(i)}_j\})$ 
be a closed point on the moduli space 
$\mathcal{M}^{\rm irr}_{n}(\boldsymbol{\nu})$.
Let $T_{\mathcal{M}^{\rm irr}_{n}(\boldsymbol{\nu})/ T_n,\mathbf{x}}$
be the tangent space of $\mathcal{M}^{\rm irr}_{n}(\boldsymbol{\nu})$
over $T_n$ at $\mathbf{x}$.
There exists a canonical isomorphism 
\begin{equation*}
T_{\mathcal{M}^{\rm irr}_{n}(\boldsymbol{\nu})/ T_n, \mathbf{x}}  
\xrightarrow{\, \sim \, } \mathbb{H}^1(\mathbb{P}^1, \cF^{\bullet}_\mathbf{x}).
\end{equation*}
}
\end{Prop}

As in \cite[Proof of Proposition 6.1]{IIS} and \cite[Proof of Proposition 7.2]{Ina}, 
we define a pairing
\begin{equation}\label{2020.5.11.14.00}
\begin{aligned}
\omega_{\mathbf{x}} \colon \mathbb{H}^1(\mathbb{P}^1, \cF_{\mathbf{x}}^{\bullet}) 
\otimes \mathbb{H}^1(\mathbb{P}^1, \cF_{\mathbf{x}}^{\bullet}) 
&\lra \mathbb{H}^2(\mathbb{P}^1, \Omega_{\mathbb{P}^1}^{\bullet}) 
\cong \mathbb{C}\\
v \otimes v' &\longmapsto \omega_{\mathbf{x}}(v,v'),
\end{aligned}
\end{equation}
where we put 
\begin{equation*}
\omega_{\mathbf{x}}(v,v'):=
[(\{  \Tr(  u_{\alpha\beta} \circ u_{\beta\gamma}') \}, 
-\{ \Tr ( u_{\alpha\beta} \circ  v_{\beta}' ) - \Tr (v_{\alpha} \circ u'_{\alpha\beta}) \} )]
\end{equation*}
for $v=[(\{ u_{\alpha\beta} \}, \{ v_{\alpha} \})]$
and $v'=[(\{ u_{\alpha\beta}' \}, \{ v_{\alpha}' \})]$.
Here we consider in \v{C}ech cohomology with respect to an affine open covering 
$\{ U_{\alpha} \}$ 
of $\mathbb{P}^1$, 
$\{ u_{\alpha\beta} \} \in C^1(\cF_{\mathbf{x}}^0)$, 
$\{ v_{\alpha} \} \in C^0(\cF^1_{\mathbf{x}})$.
By \cite[Proposition 7.2 and Proposition 7.3]{Ina},
the 2-form $\omega_{\mathbf{x}}$ gives 
a symplectic structure on each fiber of 
$\pi_{T_n} \colon \mathcal{M}^{\rm irr}_{n}(\boldsymbol{\nu}) \rightarrow T_n$.

\subsection{Isomonodromic deformation
and isomonodromic 2-form}\label{SS IMD by c c}

Now we will define isomonodromic deformations on 
the moduli space $\mathcal{M}^{\rm irr}_{n}(\boldsymbol{\nu})$.
Let
\begin{equation}\label{2025_11_19_13_20}
d \pi_{T_n}
\colon T_{\mathcal{M}^{\rm irr}_{n}(\boldsymbol{\nu}) ,\mathbf{x}} 
\longrightarrow 
T_{T_n,\pi_{T_n}(\mathbf{x})}
\end{equation}
be the differential of the morphism $\pi_{T_n}
\colon \mathcal{M}^{\rm irr}_{n}(\boldsymbol{\nu}) \rightarrow T_n$. 
The morphism \eqref{2025_11_19_13_20} has 
the following description: 
\begin{equation*}\label{2025_10_9_13_34}
\begin{aligned}
\mathbb{H}^1(\mathbb{P}^1, \cG^{\bullet}_{\mathbf{x}}) 
&\longrightarrow H^1 (\mathbb{P}^1, \Theta_{\mathbb{P}^1} (-D(\bt))) \\
[(\{ u_{\alpha \beta} (v) \} , \{ v_{\alpha} (v) \} )]  &\longmapsto 
[(\{ \mathrm{symb}_1( u_{\alpha \beta} (v)) \}  )] .
\end{aligned}
\end{equation*}

We formulate the isomonodromic deformation on the moduli space 
$\mathcal{M}^{\rm irr}_{n}(\boldsymbol{\nu})$ as follows.

\begin{Def}\label{Prop explicit description IMD}
We define a splitting
$D_{\rm IMD} \colon 
T_{T_n,\pi_{T_n}(\mathbf{x})}\rightarrow
T_{\mathcal{M}^{\rm irr}_{n}(\boldsymbol{\nu}) ,\mathbf{x}} $
of \eqref{2025_11_19_13_20} by
\begin{equation}\label{FormulaIMD}
\begin{aligned}
H^1 (\mathbb{P}^1, \Theta_{\mathbb{P}^1} (-D(\bt))) 
&\longrightarrow
\mathbb{H}^1(\mathbb{P}^1, \cG^{\bullet}_{\mathbf{x}})  \\
 [(\{ d_{\alpha \beta} (v) \}  )] &\longmapsto 
[(\{ \iota(\nabla)(d_{\alpha \beta} (v)) \} , \{ 0 \} )] .
\end{aligned}
\end{equation}
For $v \in T_{T_n,\pi_{T_n}(\mathbf{x})}$,
we say $D_{\rm IMD}(v)$ is the {\it isomonodromic deformation of $\mathbf{x}$ along $v$}.
\end{Def}

This formulation comes from
the notion of  integrable deformations of connections. 
Indeed, Inaba has introduced the notion
of {\it horizontal lifts} of the universal families of connections on the moduli spaces of
connections 
(\cite[the proof of Proposition 8.1]{Ina}, 
\cite[the proof of Theorem 6.2]{IS}, 
\cite[Theorem 0.1]{Ina19}, 
\cite[Definition 10.1]{Ina23}). 
The horizontal lifts are locally 
restrictions of the families of integrable connections
to first order infinitesimal neighborhoods of the base parameter spaces.
The existence and the uniqueness of the horizontal lifts have been proved
in \cite[the proof of Proposition 8.1]{Ina}.
By using the notion of horizontal lifts, 
we have a splitting of 
$d \pi_{T_n}
\colon T_{\mathcal{M}^{\rm irr}_{n}(\boldsymbol{\nu}) ,\mathbf{x}} 
\rightarrow 
T_{T_n,\pi_{T_n}(\mathbf{x})}$. 
By \cite[Proposition 3.8]{Ko2022},
the splitting given by the horizontal lifts
is equal to the splitting $D_{\rm IMD}$ in Definition \ref{Prop explicit description IMD}.
The description of the isomonodromic deformations as in 
Definition \ref{Prop explicit description IMD}
has been given in \cite[Proposition 5.2.1]{Chen} for the non-parabolic case.
In \cite[Section 6]{Hurt}
and \cite[Section 5.2]{Wong},
the more general situations are discussed. 
The deformations of underlying vector bundles of 
isomonodromic deformations are described in 
\cite[Sections 2.2 and 4.1]{BHH16},
\cite[Lemmas 3.1 and 4.3]{BHH20}, and
\cite[Proposition 3.5.7]{LL24}.

The 2-form $\omega_{\mathbf{x}}$ is 
a relative 2-form on $\mathcal{M}^{\rm irr}_{n}(\boldsymbol{\nu})$
over $T_n$.
By using the isomonodromic deformations,
the relative 2-form $\omega_{\mathbf{x}}$
gives a 2-form on the total space $\mathcal{M}^{\rm irr}_{n}(\boldsymbol{\nu})$
as follows.

\begin{Def}[{\cite[Section 4.4]{Ko2022}}]
We define a pairing
\begin{equation*}
\begin{aligned}
\omega_{{\rm IMD},\mathbf{x}} \colon 
\mathbb{H}^1(\mathbb{P}^1, \cG_{\mathbf{x}}^{\bullet}) 
\otimes \mathbb{H}^1(\mathbb{P}^1, \cG_{\mathbf{x}}^{\bullet}) 
&\lra \mathbb{H}^2(\mathbb{P}^1, \Omega_{\mathbb{P}^1}^{\bullet}) 
\cong \mathbb{C}\\
v \otimes v' &\longmapsto \omega_{{\rm IMD},\mathbf{x}}(v,v'),
\end{aligned}
\end{equation*}
where we put 
\begin{equation}\label{2020.5.11.14.00_IMD}
\omega_{{\rm IMD},\mathbf{x}}(v,v'):=
[(\{  \Tr( \eta_{\nabla}( u_{\alpha\beta}) \circ \eta_{\nabla}( u_{\beta\gamma}')) \}, 
-\{ \Tr (\eta_{\nabla}( u_{\alpha\beta}) \circ  v_{\beta}' ) 
- \Tr (v_{\alpha} \circ \eta_{\nabla}( u'_{\alpha\beta})) \} )]
\end{equation}
for $v=[(\{ u_{\alpha\beta} \}, \{ v_{\alpha} \})]$
and $v'=[(\{ u_{\alpha\beta}' \}, \{ v_{\alpha}' \})]$.
Here $\eta_{\nabla}$ is defined in \eqref{defETA}, and
we consider in \v{C}ech cohomology with respect to an affine open covering 
$\{ U_{\alpha} \}$ 
of $\mathbb{P}^1$, 
$\{ u_{\alpha\beta} \} \in C^1(\cG_{\mathbf{x}}^0)$, 
$\{ v_{\alpha} \} \in C^0(\cG^1_{\mathbf{x}})$.
We call the 2-form $\omega_{{\rm IMD},\mathbf{x}}$ 
the {\it isomonodromic 2-form} on $\mathcal{M}^{\rm irr}_{n}(\bnu)$ at $\mathbf{x}$.
\end{Def}

Since 
the composition 
$$
\begin{aligned}
\mathbb{H}^1(\mathbb{P}^1, \cF_{\mathbf{x}}^{\bullet}) 
\longrightarrow
\mathbb{H}^1(\mathbb{P}^1, \cG_{\mathbf{x}}^{\bullet}) 
&\xrightarrow{\ \eta_{\nabla}  \ }
\mathbb{H}^1(\mathbb{P}^1, \cF_{\mathbf{x}}^{\bullet})  \\
[(\{ u_{\alpha\beta} \}, \{ v_{\alpha} \} )] 
&\longmapsto  [(\{ \eta_{\nabla}(u_{\alpha\beta}) \}, \{  v_{\alpha} \} )]
\end{aligned}
$$
is the identity, 
the induced relative 2-form on 
$\mathcal{M}^{\rm irr}_{n}(\bnu)$ over $T_n$
by $\omega_{{\rm IMD},\mathbf{x}}$
is the symplectic form $\omega_{\mathbf{x}}$ in \eqref{2020.5.11.14.00}.
By \eqref{FormulaIMD} and \eqref{2020.5.11.14.00_IMD},
for any $v \in T_{T_n,\pi_{T_n}(\mathbf{x})}$,
we have
$$
\iota_{D_{\rm IMD}(v)} \omega_{{\rm IMD},\mathbf{x}}=0.
$$
Here $\iota_{D_{\rm IMD}(v)}$
is interior product with 
$D_{\rm IMD}(v) \in T_{\mathcal{M}^{\rm irr}_{n}(\boldsymbol{\nu}) ,\mathbf{x}} $.
So the isomonodromic 2-form is the 2-form 
on the moduli space $\mathcal{M}^{\rm irr}_{n}(\boldsymbol{\nu})$
such that
\begin{itemize}

\item the restriction of the 2-form on fibers of 
$\pi_{T_n} \colon \mathcal{M}^{\rm irr}_{n}(\boldsymbol{\nu}) \rightarrow T_n$
coincides with the symplectic form \eqref{2020.5.11.14.00}, and

\item the interior product with the images of
$D_{\rm IMD} \colon T_{T_n,\pi_{T_n}(\mathbf{x})}
\rightarrow T_{\mathcal{M}^{\rm irr}_{n}(\boldsymbol{\nu}) ,\mathbf{x}} $
for each $\mathbf{x}$
vanishes.

\end{itemize}

This 2-form is extended to the case 
of irregular singularities as a generalized isomonodromic 2-form
in \cite[Definition 11.4]{Ina23}.

\section{Apparent singularities}\label{Sect_Apparent_S}

Our purpose is to derive the Garnier system. 
Our idea is to give good coordinates on the moduli space
$\mathcal{M}^{\rm irr}_{n}(\boldsymbol{\nu})$
and to calculate the isomonodromic 2-form by the coordinates explicitly. 
In this section, we will introduce 
coordinates on the moduli space 
$\mathcal{M}^{\rm irr}_{n}(\boldsymbol{\nu})$.
Moreover, we will construct a universal family
of quasi-parabolic connections parametrized by these 
coordinates.
The argument in this section is a special case of \cite{KLSS} and \cite{DiarraLoray}.

\subsection{Apparent singularities}\label{SubSect:AppGL2}

We take 
$\boldsymbol{\nu} \in N_{n,-1}$. 
For this $\boldsymbol{\nu}$,
we consider the moduli space 
$\mathcal{M}^{\rm irr}_{n}(\boldsymbol{\nu})$.
Let 
$(E, \nabla, \{ l^{(i)}_j\}) $
be an irreducible rank 2 $(\boldsymbol{t},\boldsymbol{\nu})$-quasi-parabolic connection
over $\mathbb{P}^1$
for $\boldsymbol{t} \in T_n$.
That is, 
$(E, \nabla, \{ l^{(i)}_j\})  \in \mathcal{M}^{\rm irr}_{n}(\boldsymbol{\nu})$
over $\boldsymbol{t}$.
Since $\boldsymbol{\nu} \in N_{n,-1}$,
we have $\deg (E)=-1$.
Let $D(\boldsymbol{t})$ be the divisor on $\mathbb{P}^1$ defined by
$D(\boldsymbol{t}) = \sum_{i=1}^n [t_i:1]$
for $\bt \in T_n$.

First we assume that $\dim_{\mathbb{C}} H^1(\mathbb{P}^1,E)=0$ 
for the underlying rank 2 vector bundle $E$.
By the Riemann--Roch theorem, 
we have $\dim_{\mathbb{C}} H^0(\mathbb{P}^1,E)=1$.
For an element of $H^0({\mathbb{P}^1},E)$, 
we define 
the sequence of $\mathbb C$-linear maps 
\begin{equation}\label{2023_7_11_12_46}
\varphi_\nabla \colon \mathcal O_{\mathbb{P}^1} \longrightarrow
 E \xrightarrow{\ \nabla \ } E\otimes\Omega^1_{\mathbb{P}^1}(D(\boldsymbol{t})) 
 \longrightarrow 
 E/ \mathcal O_{\mathbb{P}^1} \otimes\Omega^1_{\mathbb{P}^1}(D(\boldsymbol{t})) .
 \end{equation}
This composition $\varphi_\nabla$ is 
an $\mathcal O_{\mathbb{P}^1}$-linear map.
Since $(E, \nabla, \{ l^{(i)}_j\}) $
is irreducible, we have $\varphi_\nabla \neq 0$. 
We call the global section in $H^0(\mathbb{P}^1,E)$ in \eqref{2023_7_11_12_46} 
the {\it cyclic vector}.
We define $E_0\subset E$ as the rank $2$ locally free subsheaf 
spanned by $\mathcal O_{\mathbb{P}^1}$ and 
$$
\operatorname{Im}\left\{\nabla|_{\mathcal O_{\mathbb{P}^1}} \otimes 
\operatorname{Id}_{(\Omega^1_{\mathbb{P}^1}(D(\boldsymbol{t})))^{-1}} 
\colon (\Omega^1_{\mathbb{P}^1}(D(\boldsymbol{t})))^{-1} \to E \right\}. 
$$ 
We may check 
$ E_0\cong 
 \mathcal O_{\mathbb{P}^1}\oplus (\Omega^1_{\mathbb{P}^1}(D(\boldsymbol{t})))^{-1}$.
We denote by 
\begin{equation}\label{eq:phi_nabla}
 \phi_\nabla \colon 
  \mathcal O_{\mathbb{P}^1}\oplus (\Omega^1_{\mathbb{P}^1}(D(\boldsymbol{t})))^{-1}  
  \longrightarrow E
\end{equation}
the canonical inclusion morphism, and define a connection $\nabla'$ 
on $ \mathcal O_{\mathbb{P}^1}
\oplus (\Omega^1_{\mathbb{P}^1}(D(\boldsymbol{t})))^{-1}$ by
\begin{equation}\label{2023_7_13_12_39}
 \nabla' = \phi_\nabla^* (\nabla) .
\end{equation}
We note that the polar divisor of $\nabla'$ is $D(\boldsymbol{t})+B$ where 
\begin{equation}\label{Def_Div_B}
B=\mathrm{div}(\varphi_\nabla ).
\end{equation}
We note that
$ \deg(B)=n-3$.
From now on, moreover, we assume that $B$ is reduced, 
with support disjoint from $D(\boldsymbol{t})$. 
We have 
$B= \sum_{j=1}^{n-3}[q_j:1]$,
where $q_1,\ldots,q_{n-3} \in \mathbb{C}$.
Remark that $q_{j_1} \neq q_{j_2}$ ($j_1\neq j_2$)
and $q_j \notin D(\boldsymbol{t})$ for all $j$. 

\begin{Def}\label{2023_8_22_13_40}
Assume that $\varphi_\nabla \neq 0$ and 
$\mathrm{div}(\varphi_\nabla )$ is reduced, with support disjoint from $D(\bt)$.
We call
the points of the support 
$\{ [q_1:1],\ldots,[q_{n-3}:1]\}$ of $\mathrm{div}(\varphi_\nabla )$
the {\it apparent singularities of $(E,\nabla)$}.
\end{Def}

\subsection{Companion normal form}\label{Sect_CNF}

In \eqref{2023_7_13_12_39},
a connection
$$
\nabla'
\colon  \mathcal O_{\mathbb{P}^1}\oplus (\Omega^1_{\mathbb{P}^1}(D(\boldsymbol{t})))^{-1}
\longrightarrow 
\left( 
 \mathcal O_{\mathbb{P}^1}\oplus (\Omega^1_{\mathbb{P}^1}(D(\boldsymbol{t})))^{-1}
\right) 
\otimes \Omega^1_{\mathbb{P}^1}(D(\bt)+B) 
$$
is defined for
an irreducible rank 2 $(\boldsymbol{t},\boldsymbol{\nu})$-quasi-parabolic connection
$(E, \nabla, \{ l^{(i)}_j\}) $ with $H^1(\mathbb{P}^1,E)=0$. 
We normalize the connection $\nabla'$
by an element 
of the automorphism group $\mathrm{Aut}(E_0)$ of $E_0$.
Then we get the unique companion normal form
\begin{equation}\label{eq:normal_form}
 \nabla'=
 \begin{pmatrix}\operatorname{d} & \beta\\
 1 & \delta \end{pmatrix}
 \colon  \mathcal O_{\mathbb{P}^1}\oplus (\Omega^1_{\mathbb{P}^1}(D(\boldsymbol{t})))^{-1}
\longrightarrow 
\left( \mathcal O_{\mathbb{P}^1}\oplus (\Omega^1_{\mathbb{P}^1}(D(\boldsymbol{t})))^{-1} \right)
\otimes \Omega^1_{\mathbb{P}^1}(D(\boldsymbol{t})+B) 
\end{equation}
where
\begin{itemize}
\item $\operatorname{d}$ is the exterior derivative,
\item 
$\beta \in H^0 (\mathbb{P}^1, \Omega^{\otimes 2}_{\mathbb{P}^1}(2D(\boldsymbol{t})+B))$
\item 
$\delta : (\Omega^1_{\mathbb{P}^1}(D(\boldsymbol{t})))^{-1}
\longrightarrow (\Omega^1_{\mathbb{P}^1}(D(\boldsymbol{t})))^{-1}
\otimes \Omega^1_{\mathbb{P}^1}(D(\boldsymbol{t})+B)$ is a connection.
\end{itemize}
Here automorphisms of $E_0$ such that 
the $(1,1)$-entry and the $(2,1)$-entry of \eqref{eq:normal_form} are preserved 
are scalar automorphisms $\mathbb{C}^{\times} \subset \mathrm{Aut}(E_0)$.

Now we give a collection of transition functions 
and a collection of  connection matrices of \eqref{eq:normal_form}.
First we take an affine open covering of $\mathbb{P}^1$ as follows:
\begin{equation}\label{coverCNF}
U_0' = \mathbb{P}^1 \setminus \{ [1:0] \} \quad \text{and} \quad 
U_\infty' = \mathbb{P}^1 \setminus \{ [0:1] \}.
\end{equation}
Denote by $x$ the coordinate $[a:b] \mapsto a/b$ on $U_0'$
and by $w$ the coordinate $[a:b] \mapsto b/a$ on $U_\infty'$.
Let $T(x)$ be a polynomial in $x$ defined by 
$$
\begin{aligned}
T(x) = \prod_{i=1}^{n-1} (x -t_i) = x (x-1) \prod_{i=1}^{n-3} (x -t_i).
\end{aligned}
$$
We set
\begin{equation}\label{1stGamma}
\gamma_{0}(x) := \frac{1}{T(x)} 
\quad \text{and} \quad 
\gamma_{\infty} (w) := \frac{-1}{w^{n}T(1/w)} 
\end{equation}
The 1-forms 
$\gamma_{0}(x) \operatorname{d}\! x 
\in \Omega^1_{\mathbb{P}^1}(D)|_{U_0'}$
and 
$\gamma_{\infty} (w)\operatorname{d}\! w
\in  \Omega^1_{\mathbb{P}^1}(D(\boldsymbol{t}))|_{U_\infty'}$
induces local trivializations of 
$\mathcal{O}_{\mathbb{P}^1} \oplus (\Omega^1_{\mathbb{P}^1}(D(\boldsymbol{t})))^{-1}$.
The transition function 
of $ \mathcal O_{\mathbb{P}^1}\oplus (\Omega^1_{\mathbb{P}^1}(D(\boldsymbol{t})))^{-1}$ 
is as follows:
\begin{equation}\label{tran_functCNF}
M_{0\infty}':=
\begin{pmatrix}
1 & 0 \\
0 & w^{n-2}
\end{pmatrix}\colon 
\mathcal O^{\oplus 2}_{U_{\infty}'} |_{U_{0}' \cap  U_{\infty}'} 
\longrightarrow 
\mathcal O^{\oplus 2}_{ U_{0}'} |_{U_{0}' \cap  U_{\infty}'} .
\end{equation}
Let $\Omega_{0}'$ and $\Omega_{\infty}'$
be connection matrices of \eqref{eq:normal_form}
with respect to the local trivializations as above.
We describe these connection matrices as follows.
\begin{equation}\label{conn_matCNF}
\left\{ 
\begin{aligned}
&\Omega_{0}' = 
\begin{pmatrix}
0 &   \beta_0(x) \\
 \gamma_0(x) &  \delta_0(x) 
\end{pmatrix} \operatorname{d}\! x \\
& \Omega_{\infty}'  = 
 (M_{0\infty}')^{-1} \operatorname{d}\!   M_{0\infty}'
 + ( M_{0\infty}')^{-1} \Omega_{0}'  M_{0\infty}'.
\end{aligned}
\right.
\end{equation}
Here $ \gamma_0$ is defined in \eqref{1stGamma}, and 
$  \beta_0(x) \operatorname{d}\! x,  \delta_0(x)\operatorname{d}\! x$
are some elements of $\Omega^1_{\mathbb{P}^1}(D(\boldsymbol{t}))|_{ U_0'}$.
We will give explicit forms of  
$  \beta_0(x)$ and $\delta_0(x)$
in \eqref{1stBetaDelta} below.

Let $\mathcal{M}^{\rm irr}_{n}(\boldsymbol{\nu})^0$
be a Zariski open subset of $\mathcal{M}^{\rm irr}_{n}(\boldsymbol{\nu})$
defined by
$$
\mathcal{M}^{\rm irr}_{n}(\boldsymbol{\nu})^0
=  \left\{  (\boldsymbol{t},E, \nabla, \{ l^{(i)}_j\})
\in \mathcal{M}^{\rm irr}_{n}(\boldsymbol{\nu})
\ \middle| \ 
\begin{array}{l}
H^1(\mathbb{P}^1,E)=0 \\
q_{j_1} \neq q_{j_2} \ (j_1\neq j_2) \\
q_j \neq t_i \ (1\leq j\leq n-3, 1\leq i \leq n) 
\end{array}
\right\} .
$$
We set 
$$
\mathcal M_{\textrm{App}} := \left\{  
\begin{array}{l}
(\{(q_j,\zeta_j)\}_{1\leq j \leq n-3},(t_i)_{1\leq i \leq n-3}) \\
\in  \mathrm{Sym}^{n-3} (\mathbb{C}^2)
\times \mathbb{C}^{n-3}  
\end{array}
\  \middle| \  
\begin{array}{l}
q_{j_1} \neq q_{j_2}\  (j_1 \neq j_2) ,\\
  t_{i_1} \neq t_{i_2}\ (i_1 \neq i_2) \\
t_i \neq 0,1 
 \text{ and } q_j \neq 0,1,t_i
\end{array}
\right\}.
$$

\begin{Def}\label{Def_zeta_fApp}
We define 
$\zeta_j \in \mathbb{C}$ by
$$
\zeta_j = \frac{\mathrm{res}_{[q_j:1]} (\beta) }{\gamma_{0} (q_j) \operatorname{d}\! x}.
$$
Here $\beta$ is in \eqref{eq:normal_form}
and $\gamma_0$ is in \eqref{1stGamma}. 
Remark that 
$\beta \in H^0 (\mathbb{P}^1, \Omega^{\otimes 2}_{\mathbb{P}^1}(2D(\boldsymbol{t})+B))$.
By the apparent singularities and the corresponding $\zeta_j$,
we define a morphism $f_{\textrm{App}} $ by
$$
\begin{aligned}
f_{\textrm{App}}  \colon
\mathcal{M}^{\rm irr}_{n}(\boldsymbol{\nu})^0 &\longrightarrow 
\mathcal M_{\textrm{App}}  \\
(\boldsymbol{t},E, \nabla, \{ l^{(i)}_j\}) &\longmapsto 
(\{(q_j,\zeta_j)\}_{1\leq j \leq n-3},(t_i)_{1\leq i \leq n-3}),
\end{aligned}
$$
where $q_1,\ldots,q_{n-3}$ are apparent singularities of 
$(\boldsymbol{t},E, \nabla, \{ l^{(i)}_j\})$.
We have a natural morphism 
$$
\begin{aligned}
\mathcal M_{\textrm{App}}  &\longrightarrow T_n \\
(\{(q_j,\zeta_j) \},t_i)_{1\leq i,j \leq n-3} &\longmapsto (t_1,\ldots,t_{n-3},0,1,\infty),
\end{aligned}
$$
and a commutative diagram 
$$
\xymatrix{
\mathcal{M}^{\rm irr}_{n}(\boldsymbol{\nu})^0
 \ar[rr]^-{f_{\textrm{App}} }  \ar[dr] && \mathcal M_{\textrm{App}}  \ar[ld] \\
& T_n \rlap{.} &
}
$$

\end{Def}

Now we give an explicit description of 
$\beta_0(x)$ and $\delta_0(x) $
in \eqref{conn_matCNF} by using the data 
of the image $f_{\textrm{App}} (\boldsymbol{t},E, \nabla, \{ l^{(i)}_j\})$.
By the third condition of Definition \ref{DefParaConn},
the eigenvalues of the residue matrices of $\nabla$ are \eqref{Table_Nu_Intro}.
Since these eigenvalues are invariants under 
the transformation of $\nabla$ by $\phi_{\nabla}$ in \eqref{eq:phi_nabla},
we have that 
$$
\begin{aligned}
\mathrm{res}_{[t_i:1]} (\Omega_{0}'  )
&=\begin{pmatrix}
0 &- \nu_0^{(i)} \nu_1^{(i)} T'(t_i) \\
\frac{1}{T'(t_i)} &  \nu_0^{(i)}+ \nu_1^{(i)} 
\end{pmatrix} \quad 
(i=1,2,\ldots,n-1) \\
\mathrm{res}_{[1:0]}  (\Omega_{\infty} ' )
&=\begin{pmatrix}
0 & \nu_0^{(n)} \nu_1^{(n)}  \\
-1 &  1-\sum_{i=1}^{n-1} ( \nu_0^{(i)}+ \nu_1^{(i)} )
\end{pmatrix}.
\end{aligned}
$$
Here $T'(x) := \frac{dT}{dx}$.
By the definition of $\zeta_j$ in Definition \ref{Def_zeta_fApp},
we have that 
$$
\mathrm{res}_{[q_j:1]} (\Omega_{0}'  )
=\begin{pmatrix}
0 & \zeta_j \\
0 &  1 
\end{pmatrix} \quad 
(j=1,2,\ldots,n-3).
$$
We have that 
$\beta
\colon  \mathcal{O}_{\mathbb{P}^1}(2-n) \rightarrow 
\mathcal{O}_{\mathbb{P}^1}(2n-5)$
and 
$\delta \colon  \mathcal{O}_{\mathbb{P}^1}(2-n) \rightarrow 
\mathcal{O}_{\mathbb{P}^1}(n-3)$.
Then, by the argument as in \cite[Sections 3 and 4]{DiarraLoray}, we have 
\begin{equation}\label{1stBetaDelta}
\begin{aligned}
\beta_0 (x) &= \sum_{i=1}^{n-1} \frac{ -\nu_0^{(i)} \nu_1^{(i)} T'(t_i) }{x-t_i} 
+ \sum_{j=1}^{n-3} \frac{\zeta_j}{x-q_j} 
+\tilde C (x) -( \nu_0^{(n)} \nu_1^{(n)} )x^{n-3} \\
\delta_0 (x) &= \sum_{i=1}^{n-1} \frac{ \nu_0^{(i)} +\nu_1^{(i)}}{x-t_i} 
+ \sum_{j=1}^{n-3} \frac{1}{x-q_j} .
\end{aligned}
\end{equation}
Here $\tilde C(x)$ is a polynomial in $x$ such that
$\deg (\tilde C(x)) \leq n-4$.
The polynomial $\tilde C(x)$ is determined by the conditions that 
$[q_1:1],\ldots,[q_{n-3}:1]$ are apparent singularities. 
In other words, $\tilde C(x)$ is determined by the following conditions:
\begin{equation}\label{Con_Apparent}
\left( \beta_0(x) - \zeta_j  \delta_0(x) -  \frac{ \zeta_j^2}{T(x)} \right)|_{q_j} =0 \quad 
\text{for $j=1,2,\ldots,n-3$}.
\end{equation}

\begin{Def}
We set $I_0 := \{ 0,\infty \}$. 
We say the tuple
$$
((U_{\alpha}')_{\alpha \in I_0}, 
(M_{\alpha \beta}' )_{\alpha,\beta \in I_0}, 
( \Omega_{\alpha }')_{\alpha \in I_0} )
$$
of collections is {\it the companion normal form
corresponding to $(\{(q_j,\zeta_j)\}_{j},(t_i)_i) \in \mathcal M_{{\rm App}}$}.
Here we set $M_{ \beta\alpha}' := (M_{\alpha \beta}')^{-1}$ and 
$M_{\alpha \alpha}' := \mathrm{id}$.
The first collection 
$(U_{\alpha}')_{\alpha \in I_0}$ is the open covering of $\mathbb{P}^1$
defined in \eqref{coverCNF}.
The second collection 
$(M_{\alpha \beta}' )_{\alpha,\beta \in I_0}$ are the transition functions
defined in \eqref{tran_functCNF}.
The third collection 
$(\Omega_{\alpha }')_{\alpha \in I_0}$ are the connection matrices
defined in \eqref{conn_matCNF} with \eqref{1stGamma} and 
\eqref{1stBetaDelta}.
\end{Def}

\subsection{Universal family of connections}\label{SubSect_Univ_F}

Until now we described (algebraic) connections by using an affine open covering, 
but from now on we will consider (algebraic) connections 
as the corresponding analytic connections,
and we will describe connections
by using a Stein open covering.

Let $(\{\tilde t_i\}_{1 \leq i \leq n}, \{ \tilde q_j\}_{1\leq j \leq n-3})$ 
be a universal family over $\mathcal{M}_{\rm App}$.
Let $\tilde U_{\alpha_0}$ 
be an open subset of $\mathbb{P}^1 \times \mathcal{M}_{\rm App}$ defined by
\begin{equation}\label{Def_Open_Ualpha0}
\tilde U_{\alpha_0} = 
(U_0'  \times \mathcal{M}_{\rm App})
 \setminus \{ \tilde t_i , \tilde q_j \}_{ 1 \leq i \leq n-1 , 1\leq j \leq n-3} .
\end{equation}
Here $U_0'$ is the Zariski open subset of $\mathbb{P}^1$
defined in \eqref{coverCNF}.
We set 
\begin{equation}\label{Def_IndexSet_I}
I := \{ \alpha_0,  0, 1,t_i,q_j, \infty \}_{i,j =1,2,\ldots,n-3},
\end{equation}
which becomes a set of indices.
We take (analytic) open neighborhoods
$\tilde U_{t_i} \subset \mathbb{P}^1 \times \mathcal{M}_{\rm App}$ 
and $\tilde U_{q_j} \subset \mathbb{P}^1 \times \mathcal{M}_{\rm App}$ 
of $\tilde t_i$ and $\tilde q_j$
for each $1\leq i \leq n$ and $1 \leq j \leq n-3$, respectively.
We assume that 
these open neighborhoods are sufficiently small.
So we assume that $\tilde U_{\alpha} \cap \tilde U_{\beta} = \emptyset$ for any 
$\alpha,\beta \in I \setminus \{ \alpha_0 \}$.
Then we have an analytic open covering $\{ \tilde U_{\alpha} \}_{\alpha \in I} $ 
of $\mathbb{P}^1 \times \mathcal{M}_{\rm App}$.
Let $\tilde M_{t_i}(\boldsymbol{t})$ be the matrix 
over $\mathcal{M}_{\rm App}$
defined by
\begin{equation}\label{trans_Mti}
\tilde M_{t_i}(\boldsymbol{t})
= 
\begin{pmatrix}
1 & -\nu^{(i)}_0 T'(t_i) \\
0 & 1
\end{pmatrix} \quad i=1,2,\ldots, n-3,n-2,n-1.
\end{equation}
Here $t_{n-2} =0$, $t_{n-1}=1$.
Let $\tilde M_{\infty}$ be the constant matrix defined by
\begin{equation}\label{trans_Minf}
\tilde M_{\infty}
= 
\begin{pmatrix}
1 & \nu^{(n)}_0  \\
0 & 1
\end{pmatrix} .
\end{equation}
Let $\tilde M_{q_j}(x;q_j,\zeta_j)$ 
be the matrix over $\tilde U_{\alpha_0}  \cap \tilde U_{q_j} $ defined by
\begin{equation}\label{trans_Mqj}
\tilde M_{q_j}(x;q_j,\zeta_j)=
\begin{pmatrix}
1 & \frac{\zeta_j}{x-q_j} \\
0 & \frac{1}{x-q_j}
\end{pmatrix}.
\end{equation}
We define a matrix $\tilde M_{\alpha_0\alpha}$
over $\tilde U_{\alpha_0} \cap \tilde U_{\alpha}$ ($\alpha \in I $) by
\begin{equation}\label{tran_functUNIV}
\tilde M_{\alpha_0\alpha}
:= \left\{ 
\begin{aligned}
& \mathrm{id} &&\alpha=\alpha_0  \\
&\tilde M_{\alpha}(\boldsymbol{t})   &&\alpha=0,1, t_i \quad (1\leq i \leq n-3)  \\
&\tilde M_{q_j}(x;q_j,\zeta_j)   &&\alpha = q_j \quad ( 1\leq j \leq n-3)  \\
&M_{0\infty}' \tilde  M_{\infty}   && \alpha=\infty .
\end{aligned}
\right.
\end{equation}
Here $M_{0\infty}'$ is defined in \eqref{tran_functCNF}.

We define a matrix $\tilde \Omega_{\alpha}$ ($\alpha \in I $) by
\begin{equation}\label{conn_matUNIV}
\tilde \Omega_{\alpha}:= 
\left\{
\begin{aligned}
&  \Omega_{0} && \alpha = \alpha_0 \\
&\tilde M_{\alpha_0 \alpha}^{-1} \operatorname{d}\! \tilde M_{\alpha_0 \alpha}
+ \tilde M_{\alpha_0 \alpha}^{-1} \Omega_{0} \tilde M_{\alpha_0 \alpha}
&& \alpha \in I \setminus \{ \alpha_0 \}.
\end{aligned}
\right.
\end{equation}
For each $t_i$, the matrix $\tilde \Omega_{t_i}$ has a simple pole along $\tilde t_i$.
By the matrices \eqref{trans_Mti} and \eqref{trans_Minf},
the residue matrices are lower triangular matrices
\begin{equation*}\label{ResConnMatti}
\mathrm{res}_{\tilde t_i} ( \tilde \Omega_{t_i}) 
=
\begin{pmatrix}
\nu^{(i)}_0 & 0 \\
\frac{1}{T'(t_i)} & \nu^{(i)}_1
\end{pmatrix} \quad \text{and}
\quad 
\mathrm{res}_{\tilde t_n} ( \tilde \Omega_{t_n}) 
=
\begin{pmatrix}
\nu^{(n)}_0 & 0 \\
-1 & \nu^{(n)}_1
\end{pmatrix},
\end{equation*}
where $1\leq i \leq n-1$.
The matrix $\tilde \Omega_{q_j}$ has the following form: 
$$
\tilde \Omega_{q_j}  =
\begin{pmatrix}
- \zeta_j  \gamma_0(x) & 
\frac{ \beta_0(x) - \zeta_j  \delta_0(x) - \zeta_j^2  \gamma_0(x) }{x-q_j} \\
(x-q_j) \gamma_0(x) &  \delta_0(x) +\zeta_j  \gamma_0(x) - \frac{1}{x-q_j}
\end{pmatrix}\operatorname{d}\!x. 
$$
By the description of $\delta_0$ in \eqref{1stBetaDelta},
the $(2,2)$-entry of $\tilde \Omega_{q_j}$ does not have a pole along $\tilde q_j$.
By the condition that $[q_j:1]$ is an apparent singularity, 
the $(1,2)$-entry of $\tilde \Omega_{q_j}$ does not have a pole along $\tilde q_j$.

\begin{Def}\label{Def:UnivFami}
We say
\begin{equation}\label{UnivFamily}
( \tilde{\boldsymbol{t}},  (\tilde U_{\alpha})_{\alpha \in I},
(\tilde M_{\alpha_0\alpha} )_{\alpha \in I}  , (\tilde \Omega_{\alpha})_{\alpha \in I} ,
\{\tilde  l^{(i)}_{\bullet} \}_{1\leq i \leq n} ),
\end{equation}
of collections is {\it a universal family of $\boldsymbol{\nu}$-quasi-parabolic connections 
parametrized by $\mathcal M_{{\rm App}}$}.
Here $\tilde {\boldsymbol{t}}$ is $(\tilde t_1,\ldots,\tilde t_{n-3}, 0,1,\infty)$.
The collection 
$(\tilde U_{\alpha})_{\alpha \in I}$ is the analytic open covering of 
$\mathbb{P}^1 \times \mathcal{M}_{\rm App}$.
The collection 
$(\tilde M_{\alpha_0\alpha} )_{\alpha \in I} $ is the transition functions
on $\tilde U_{\alpha_0} \cap \tilde U_{\alpha}$
defined in \eqref{tran_functUNIV}.
The collection 
$ (\tilde \Omega_{\alpha})_{\alpha \in I} $ is the connection matrices
on $ \tilde U_{\alpha}$
defined in \eqref{conn_matUNIV}. 
The collection $\{ \tilde l^{(i)}_{\bullet} \}_{1\leq i \leq n}$ is
the quasi-parabolic structures defined by 
$$
 \tilde l^{(i)}_0 = 
\left. \begin{pmatrix}
\mathcal{O}_{\mathbb{P}^1 \times \mathcal{M}_{\rm App}}  \\
\mathcal{O}_{\mathbb{P}^1 \times \mathcal{M}_{\rm App}} 
\end{pmatrix} \right|_{\tilde t_i}
\supset
 \tilde l^{(i)}_1 = 
\left. \begin{pmatrix}
0 \\
\mathcal{O}_{\mathbb{P}^1 \times \mathcal{M}_{\rm App}} 
\end{pmatrix} \right|_{\tilde t_i}
\supset
 \tilde l^{(i)}_2
=\begin{pmatrix}
0 \\
0
\end{pmatrix} 
$$
for any $i$.
\end{Def}

\section{Calculation of infinitesimal deformation}\label{Sect_Calcu_ID}

In this section, we will calculate the isomonodromic 2-form by
using the universal family in Definition \ref{Def:UnivFami}. 
Let $\mathbf{x}=(\boldsymbol{t},E, \nabla, \{ l^{(i)}_j\})$ 
be a closed point on the Zariski open subset $\mathcal{M}^{\rm irr}_{n}(\boldsymbol{\nu})^0$
of the moduli space.
We describe 
$$
\begin{aligned}
T_{\mathcal M_{\textrm{App}}, f_{\rm App} (\mathbf{x})}
&\longrightarrow \mathbb{H}^1 (\mathbb{P}^1, \mathcal{G}_{\mathbf{x}}^{\bullet}) 
\end{aligned}
$$
by using the universal family \eqref{UnivFamily}.
Let $M_0$ be 
an affine open subset of $\mathcal M_{\textrm{App}}$
such that $f_{\rm App} (\mathbf{x}) \in  M_0$. 
Let $\mathrm{Spec}\, \mathbb{C}[\epsilon]
\rightarrow M_0$
be the morphism corresponding to 
$v \in  T_{\mathcal M_{\textrm{App}}, f_{\rm App} (\mathbf{x})}$, 
 where $\epsilon^2 =0$.
We denote the images of an element $f$ of 
the coordinate ring of $M_0$ 
under $\mathrm{Spec}\, \mathbb{C}[\epsilon]
\rightarrow M_0$
by $f + \epsilon v[f]$.
In particular, let  
$$
\begin{aligned}
q_j + \epsilon v[q_j], \ 
\zeta_j + \epsilon v[\zeta_j],  \
t_i + \epsilon v[t_i] \in \mathbb{C}[\epsilon] \ \ (i,j=1,2, \ldots,n-3)
\end{aligned}
$$
be 
the images of the generators of 
this coordinate ring.
Here 
$$
q_j  , \  v[q_j], \  \zeta_j , \  v[\zeta_j],\ 
 t_i, \   v[t_i] \in \mathbb{C}.
$$
We set 
$$
\begin{aligned}
\boldsymbol{q} &:= (q_1,q_2 ,\ldots, q_{n-3}), \\
\boldsymbol{\zeta} &:= (\zeta_1,\zeta_2 ,\ldots, \zeta_{n-3}), \\
\boldsymbol{t} &:= (t_1,t_2 ,\ldots, t_{n-3}, 0 ,1, \infty ),
\end{aligned}
$$
and 
$$
\begin{aligned}
\boldsymbol{q} + \epsilon v [\boldsymbol{q}]&:= 
(q_1 + \epsilon v[q_1],q_2 + \epsilon v[q_2],\ldots, q_{n-3} + \epsilon v[q_{n-3}] ),\\
\boldsymbol{\zeta} + \epsilon v [\boldsymbol{\zeta}]&:= 
(\zeta_1 + \epsilon v[\zeta_1],\zeta_2 + \epsilon v[\zeta_2],\ldots, 
\zeta_{n-3} + \epsilon v[\zeta_{n-3}] ),\\
\boldsymbol{t} + \epsilon v [\boldsymbol{t}]&:= 
(t_1 + \epsilon v[t_1],t_2 + \epsilon v[t_2],\ldots, t_{n-3} + \epsilon v[t_{n-3}] , 0,1,\infty ).
\end{aligned}
$$

Let $I$ be the index set defined in \eqref{Def_IndexSet_I}.
Let $\{ \tilde U_{\alpha}\}_{\alpha \in I}$
be the analytic open subset of $\mathbb{P}^1 \times \mathcal{M}_{\rm App}$
defined in Section \ref{SubSect_Univ_F}.
Here $\tilde U_{t_i}$ and $\tilde U_{q_j}$
are open neighborhoods of the universal families $\tilde t_i$ and $\tilde q_j$ 
for $i,j$ ($1\leq i \leq n$, $1\leq j \leq n-3$).
For $f_{\rm App} (\mathbf{x}) \in \mathcal{M}_{\rm App}$,
we define a Stein open covering $\{ U_{\alpha}\}_{\alpha \in I}$ of $\mathbb{P}^1$
by the restriction of 
$\{ \tilde U_{\alpha}\}_{\alpha \in I}$ 
under the fiber of $f_{\rm App} (\mathbf{x})$ with the projection 
$\mathbb{P}^1 \times \mathcal{M}_{\rm App} \rightarrow \mathcal{M}_{\rm App}$.
We will calculate the infinitesimal deformations of $\mathbf{x}$
 by using this Stein open covering.

\subsection{Kodaira--Spencer map}\label{SubSect_KSmap}

First, we calculate the Kodaira--Spencer map 
for the family $\tilde{\boldsymbol{t}}$ in \eqref{UnivFamily}:
$$
\begin{aligned}
T_{\mathcal M_{\textrm{App}}, f_{\rm App} (\mathbf{x})}
&\longrightarrow H^1 (\mathbb{P}^1, \Theta_{\mathbb{P}^1} (-D(\bt))) \\
v  &\longmapsto 
[\{ d_{\alpha \beta} (v) \}_{\alpha,\beta \in I}  ] ,
\end{aligned}
$$
where 
$$
d_{\beta\gamma} (v) - d_{\alpha \gamma} (v) + d_{\alpha \beta} (v)=0.
$$
Note that $d_{\alpha \beta} (v)$ is just 
the first term of the right hand side of 
\eqref{2025_11_5_11_34}.
We will describe classes in 
$H^1 (\mathbb{P}^1, \Theta_{\mathbb{P}^1} (-D(\bt)))$
by using the Stein open covering $\{ U_{\alpha}\}_{\alpha \in I}$
of $\mathbb{P}^1$.
Since we assume that
$\tilde U_{\alpha} \cap \tilde U_{\beta} = \emptyset$ for any 
$\alpha,\beta \in I \setminus \{ \alpha_0 \}$,
it is sufficient to calculate $d_{\alpha_0\alpha}(v)$ 
for $\alpha \in I \setminus \{ \alpha_0 \}$.

Let $A^{\epsilon}_{\alpha}$ ($\alpha \in I$) be 
the polynomial ring in $x_{\alpha}$ over $\mathbb{C}[\epsilon]$.
That is, $A^{\epsilon}_{\alpha}
=\mathbb{C}[\epsilon] [x_{\alpha}]$.
Here the variable $x_{\alpha}$ is defined by
$$
x_{\alpha}
= \left\{ 
\begin{aligned}
&x - t_i   &&\alpha=t_i \quad (1\leq i \leq n-3)  \\
&x   &&\alpha =\alpha_0, 0,1, q_j \quad ( 1\leq j \leq n-3)  \\
&w=1/x  && \alpha=\infty.
\end{aligned}
\right.
$$
Let  
$\sigma_{\alpha}^* \colon A^{\epsilon}_{\alpha}
\rightarrow  A^{\epsilon}_{\alpha}$ 
be the induced $\mathbb{C}[\epsilon]$-morphism 
by $\sigma_{\alpha}$
such that the pull-back of the divisor 
$ (D(\bt)\cap U_{\alpha})\times \Spec \mathbb{C}[\epsilon]$
is equal to $D_{\epsilon}(\bt)$.
If $\alpha=t_i$ ($1\leq i \leq n-3$), then 
the $\mathbb{C}[\epsilon]$-morphism $\sigma_{t_i}^*$ is
$$
\begin{aligned}
\sigma_{t_i}^* \colon A^{\epsilon}_{t_i} &\longrightarrow A^{\epsilon}_{t_i}  \\
x_{t_i}  &\longmapsto 
x_{t_i} -\epsilon v[{t_i}].
\end{aligned}
$$
If $\alpha=\alpha_0, 0,1,\infty, q_j$ ($1\leq j \leq n-3$), then 
we have
$\sigma_{\alpha}^* = \mathrm{id} $.
We calculate $d_{\alpha_0\alpha}(v) $ for each $\alpha \in I$. 
If $\alpha=t_i$ ($1\leq i \leq n-3$), then we have
\[
\begin{aligned}
((\sigma_{\alpha_0}^*)^{-1} \circ \sigma_{t_i}^* - \mathrm{id})(f(x_{t_i})) 
&= f(x_{t_i} - \epsilon v[t_i]) - f(x_{t_i}) \\
&= \epsilon \left( -v[t_i] \frac{\partial f}{\partial x_{t_i}} \right)
\end{aligned}
\]
for any $f(x_{t_i}) \in A^{\epsilon}_{t_i}$. 
Here we use the identification between $A^{\epsilon}_{t_i}$ and $A^{\epsilon}_{\alpha_0}$
given by $x_{t_i} = x - t_i$.
On the other hand, if $\alpha=0,1,\infty, q_j$ ($1\leq j \leq n-3$), then 
we have $(\sigma_{\alpha_0}^*)^{-1} \circ \sigma_{\alpha}^*  - \mathrm{id}=0$.
Then we obtain
\begin{equation}\label{VarKS}
d_{\alpha_0\alpha}(v) =
\left\{
\begin{aligned}
&-v[t_i] \frac{\partial }{\partial x_{t_i}} && \alpha= t_i \quad  ( 1\leq i \leq n-3 ) \\
& 0 && \alpha= 0,1, \infty , q_j  \quad ( 1\leq j \leq n-3 ).
\end{aligned}
\right.
\end{equation}

\subsection{Variation of 
$(\boldsymbol{t} ,E ,\nabla , \{ l^{(i)}_{\bullet} \})$}\label{SubSect_Var_Enabla}

Let
\begin{equation}\label{IdenAppCech}
\begin{aligned}
T_{\mathcal M_{\textrm{App}}, f_{\rm App} (\mathbf{x})}
&\longrightarrow \mathbb{H}^1 (\mathbb{P}^1, \mathcal{G}_{\mathbf{x}}^{\bullet}) \\
v  &\longmapsto 
[(\{ u_{\alpha \beta} (v) \}_{\alpha,\beta \in I}  , \{ v_{\alpha} (v)\}_{\alpha \in I}) ] 
\end{aligned}
\end{equation}
be the composition of the isomorphism in Proposition \ref{Prop d t s of m by c c_G}
and the differential of $f_{\rm App}$ in Definition \ref{Def_zeta_fApp}.
We will describe classes in 
$\mathbb{H}^1 (\mathbb{P}^1, \mathcal{G}_{\mathbf{x}}^{\bullet})$
by using the Stein open covering $\{ U_{\alpha}\}_{\alpha \in I}$
of $\mathbb{P}^1$.

First we calculate $u_{\alpha \beta} (v)$.
Since we assume that
$\tilde U_{\alpha} \cap \tilde U_{\beta} = \emptyset$ for any 
$\alpha,\beta \in I \setminus \{ \alpha_0 \}$,
it is sufficient to calculate $u_{\alpha_0 \alpha} (v)$ 
for $\alpha \in I \setminus \{ \alpha_0 \}$.
By \eqref{2025_11_5_11_34}, we have
\begin{equation}\label{VarKS+A}
u_{\alpha \beta} (v) = 
\bar\phi_{\beta}^{-1} \circ
(d_{\alpha \beta} (v) + g'_{\alpha \beta} (v) ) \circ 
 \bar\phi_{\beta},
\end{equation}
where $g'_{\alpha \beta} (v)$ is defined in \eqref{2025_11_5_11_33}.
Here $d_{\alpha \beta} (v)$ is \eqref{VarKS}.
Now our transition functions have the following forms: 
$$
\phi_{\alpha_0} \phi_{\alpha}^{-1}
=\left\{ 
\begin{aligned}
&\tilde M_{q_j}(x;q_j + \epsilon v [q_j], \zeta_j+ \epsilon v [\zeta_j] ) 
&&\alpha = q_j \ (1\leq j \leq n-3) \\
&\tilde  M_{t_i}(\boldsymbol{t} + \epsilon v [\boldsymbol{t}] ) 
&& \alpha = t_i \ (1\leq i \leq n-1).
\end{aligned}
\right.
$$
Here the matrices $\tilde M_{t_i}(\boldsymbol{t})$,
and $\tilde M_{q_j}(x;q_j, \zeta_j)$
are defined in \eqref{trans_Mti} and
\eqref{trans_Mqj}, respectively. 
Since $\sigma_{q_j}^*$ is the identity 
and $\tilde M_{t_i}(\boldsymbol{t}+ \epsilon v [\boldsymbol{t}] )$
is independent of $x_{t_i}$, 
we have
$$
(1 \otimes \sigma_{\alpha_0}^*)^{-1} \phi_{\alpha_0} 
\phi_{\alpha}^{-1}(1 \otimes \sigma_{\alpha_0}^*)
=
\left\{ 
\begin{aligned}
&\tilde M_{q_j}(x;q_j + \epsilon v [q_j], \zeta_j+ \epsilon v [\zeta_j] )
&&\alpha = q_j \ (1\leq j \leq n-3) \\
&\tilde M_{t_i}(\boldsymbol{t}+ \epsilon v [\boldsymbol{t}] )
&& \alpha = t_i \ (1\leq i \leq n-1),
\end{aligned}
\right. 
$$
where $t_{n-2}=0$ and $t_{n-1}=1$.
By the definition of $g'_{\alpha \beta} (v)$ in \eqref{2025_11_5_11_33},
we have
$$
  g_{\alpha_0 \alpha}' = 
\begin{cases}
  \tilde M_{\alpha}(\boldsymbol{t})^{-1} 
  \tilde  M_{\alpha} (\boldsymbol{t}+\epsilon v[\boldsymbol{t}]) 
  - \mathrm{id}  
   & \alpha=0,1, t_i \quad (1\leq i \leq n-3)\\
  \tilde M_{q_j}(x;q_j, \zeta_j)^{-1} 
  \tilde M_{q_j}(x;q_j + \epsilon v [q_j], \zeta_j+ \epsilon v [\zeta_j] )
  - \mathrm{id} &  \alpha = q_j \quad ( 1\leq j \leq n-3) \\
  (M_{0\infty}' \tilde M_{\infty})^{-1}  (M_{0\infty}' \tilde M_{\infty}) - \mathrm{id}
  &\alpha = \infty.
 \end{cases}
$$
Here the matrices 
$\tilde M_{\infty}$ and $M_{0\infty}'$
are defined in 
\eqref{trans_Minf} and
\eqref{tran_functCNF}, respectively. 
Explicitly we have
\begin{equation}\label{VarKSatiyah}
g_{\alpha_0 \alpha}' =
\left\{ 
\begin{aligned}
&\begin{pmatrix}
0 & -\nu^{(i)}_0 v[T'(t_i)] \\
0 & 0
\end{pmatrix} && \alpha = t_i \quad (1\leq i \leq n-1) \\
&\begin{pmatrix}
0 & \frac{ v[\zeta_j]}{x-q_j} \\
0 & \frac{v[q_j]}{x-q_j}
\end{pmatrix}  && \alpha =q_j \quad (1\leq j \leq n-3) \\
&\begin{pmatrix}
0 & 0 \\
0 & 0
\end{pmatrix}  && \alpha = \infty.
\end{aligned}
\right.
\end{equation}

Second we calculate $v_{\alpha} (v)$.
Let $\tilde \Omega_{\alpha}$ be the family of 
connection matrices parametrized by $\mathcal{M}_{{\rm App}}$
defined in \eqref{conn_matUNIV}.
We denote the connection matrix in $\tilde \Omega_{\alpha}$ 
corresponding to $( \{ (q_j,\zeta_j )  \}_j ,(t_i)_i)
\in \mathcal{M}_{{\rm App}}$ by 
$$
\Omega_{\alpha}(x_{\alpha}; \boldsymbol{q} ,\boldsymbol{\zeta} ,\boldsymbol{t} ).
$$
We set $U_{\alpha}^{\epsilon} = U_{\alpha }\times 
\mathrm{Spec}\, \mathbb{C}[\epsilon]$
for each $\alpha \in I$.
We have
$$
\begin{aligned}
 (\phi_{\alpha}^{-1}\otimes \mathrm{id}) 
\circ \nabla_{\epsilon} |_{U^{\epsilon}_{\alpha}} \circ \phi_{\alpha}
= \Omega_{\alpha} 
(x_{\alpha}; \boldsymbol{q} + \epsilon v [\boldsymbol{q}],
 \boldsymbol{\zeta}+ \epsilon v [\boldsymbol{\zeta}] , 
 \boldsymbol{t}+ \epsilon v [\boldsymbol{t}])  
\end{aligned}
$$
and
$$
\begin{aligned}
(1 \otimes \sigma_{\alpha}^*)^{-1} (\phi_{\alpha}^{-1}\otimes \mathrm{id}) 
\circ \nabla_{\epsilon} |_{U^{\epsilon}_{\alpha}} \circ \phi_{\alpha}
(1 \otimes \sigma_{\alpha}^*)
= \Omega_{\alpha} 
((\sigma_{\alpha}^*)^{-1}( x_{\alpha}); \boldsymbol{q} + \epsilon v [\boldsymbol{q}],
 \boldsymbol{\zeta}+ \epsilon v [\boldsymbol{\zeta}] , 
 \boldsymbol{t}+ \epsilon v [\boldsymbol{t}])  .
\end{aligned}
$$
Thus we may describe $v_{\alpha}$ as follows:
$$
\begin{aligned}
v_{\alpha} = 
(\bar\phi_{\alpha}\otimes \mathrm{id})^{-1} \circ
 \Big(\Omega_{\alpha} 
((\sigma_{\alpha}^*)^{-1}( x_{\alpha}); \boldsymbol{q} + \epsilon v [\boldsymbol{q}],
 \boldsymbol{\zeta}+ \epsilon v [\boldsymbol{\zeta}] , 
 \boldsymbol{t}+ \epsilon v [\boldsymbol{t}])  
- \Omega_{\alpha}(x_{\alpha};\boldsymbol{q},\boldsymbol{\zeta},\boldsymbol{t}) \Big) 
\circ \bar\phi_{\alpha} .
\end{aligned}
$$
When $\alpha=\alpha_0$, we have the following form: 
\begin{equation}\label{VarConnAlpha0}
v_{\alpha_0} (v) =
(\bar\phi_{\alpha_0}\otimes \mathrm{id})^{-1} \circ
\begin{pmatrix}
0 & v[ \beta_0(x)] \\
v[ \gamma_0(x)] & v[ \delta_0(x)]
\end{pmatrix}   \operatorname{d}\!x
\circ \bar\phi_{\alpha_0}.
\end{equation}
Here $\beta_0(x)$, $\gamma_0(x)$, and $\delta_0(x)$
are defined in \eqref{1stGamma} and 
\eqref{1stBetaDelta}.
When $\alpha=q_j$, we have the following form: 
\begin{equation}\label{VarConnqj}
v_{q_j} (v) =
(\bar\phi_{q_j}\otimes \mathrm{id})^{-1} \circ
\begin{pmatrix}
- v[\zeta_j  \gamma_0(x)] & 
v[\frac{ \beta_0(x) - \zeta_j  \delta_0(x) - \zeta_j^2   \gamma_0(x)}{x-q_j}] \\
v[(x-q_j) \gamma_0(x)] & 
v[ \delta_0(x)-\frac{1}{x-q_j}] + v[\zeta_j  \gamma_0(x)] 
\end{pmatrix}\operatorname{d}\!x 
\circ \bar\phi_{q_j} .
\end{equation}
Now we consider the case where $\alpha =t_i$ ($1\leq i \leq n$).
The connection matrix $\tilde \Omega_{t_i} $ has the following form
$$
\tilde \Omega_{t_i} = 
\left\{ 
\begin{aligned}
&\tilde M_{t_i} (\boldsymbol{t})^{-1} \Omega_0  \tilde M_{t_i} (\boldsymbol{t})
&& i=1,2,\ldots , n-1 \\
&(M'_{0\infty} \tilde M_{\infty})^{-1}  \operatorname{d}( M'_{0\infty} \tilde M_{\infty} )
+(M'_{0\infty} \tilde M_{\infty})^{-1} \Omega_0  (M'_{0\infty} \tilde M_{\infty} )
&& i=n.
\end{aligned}
\right.
$$
We denote the connection matrix $\tilde \Omega_{t_i}$ ($1\leq i \leq n$) by
$$
\tilde \Omega_{t_i} 
= \begin{pmatrix}
\alpha_{t_i} &  \beta_{t_i} \\
 \gamma_{t_i} &  \delta_{t_i}
\end{pmatrix} 
\operatorname{d}\! x_{t_i}.
$$
Note that $ \gamma_{t_i}  = \gamma_0(x)=\frac{1}{T(x)}$
for $i$ with $1\leq i \leq n-1$.
We denote the variation of $\tilde \Omega_{t_i}$ under $v$ by 
$v[\tilde \Omega_{t_i} ]$:
$$
v[\tilde \Omega_{t_i} ]
= \begin{pmatrix}
v[\alpha_{t_i}] & v[ \beta_{t_i}] \\
v[ \gamma_{t_i}] & v[ \delta_{t_i}]
\end{pmatrix} 
\operatorname{d}\! x_{t_i}.
$$
For $i$ with $1\leq i \leq n$, we have 
\begin{equation}\label{2025_1_17_12_21}
v_{t_i} (v) =
(\bar\phi_{t_i}\otimes \mathrm{id})^{-1} \circ
v[\tilde \Omega_{t_i} ]
\circ \bar\phi_{t_i} .
\end{equation}

\subsection{Calculation of isomonodromic 2-form}\label{SubSect_IMD2form}

Let $dq_j,d\zeta_j$, and $dt_i$ ($i,j=1,2,\ldots,n-3$) be 
the 1-forms on $\mathcal{M}_{\rm App}$ at $f_{\rm App} (\mathbf{x})$
defined by 
$dq_j (v) = v[q_j] \in \mathbb{C}$,
$d\zeta_j (v) = v[\zeta_j] \in \mathbb{C}$ ,
and $dt_i (v) = v[t_i] \in \mathbb{C}$  
for $v \in  T_{\mathcal M_{\textrm{App}}, f_{\rm App} (\mathbf{x})}$.

\begin{Thm}\label{MainTheorem1}
\it 
Let $\beta_0 (x)$, $\gamma_0(x) $, and
$\delta_0 (x)$
be the entries of the matrix \eqref{conn_matCNF} 
described in \eqref{1stGamma} and \eqref{1stBetaDelta}.
We set 
\begin{equation}\label{Def_Pj_Ktil}
\begin{aligned}
p_j &:= \zeta_j \gamma_0(q_j) +(\delta_0(x) - \frac{1}{x-q_j})|_{q_j} \\ 
\tilde K_{t_i}  &:= \mathrm{res}_{x_{t_i}=0} 
\left(  \beta_0 (x_{t_i}) \gamma_0(x_{t_i}) 
+ \frac{ \delta_0(x_{t_i})^2}{2} \right) 
\end{aligned}
\end{equation}
for $i,j =1,2,\ldots , n-3$.
Here $x_{t_i} := x-t_i$, and $\zeta_j$ is the residue of $\beta_0 (x)$
at $q_j$.
Let $\omega_{{\rm IMD},\mathbf{x}}$ be the 
2-form on $\mathcal{M}^{\rm irr}_{n}(\boldsymbol{\nu})^0$
at $\mathbf{x}$ defined by \eqref{2020.5.11.14.00}.
Then, by the identification \eqref{IdenAppCech},
we have the following equality:
$$
\begin{aligned}
 \omega_{{\rm IMD},\mathbf{x}} 
= \sum_{j=1}^{n-3} d p_j \wedge d q_j + 
\sum_{i=1}^{n-3} d \tilde K_{t_i} \wedge dt_i  .
\end{aligned}
$$
\end{Thm}

\begin{proof}
We will use the description of classes in 
$\mathbb{H}^1 (\mathbb{P}^1, \mathcal{G}_{\mathbf{x}}^{\bullet})$
given in Section \ref{SubSect_Var_Enabla}.
Take $v_1,v_2 \in T_{\mathcal M_{\textrm{App}}, f_{\rm App} (\mathbf{x})}$.
We set 
$$
u^{(k)}_{\alpha\beta} :=  u_{\alpha\beta}(v_k)
\quad \text{and} \quad 
v^{(k)}_{\alpha} :=  v_{\alpha}(v_k)
$$
for $k=1,2$ and $\alpha,\beta \in I$.
These are the cocycles corresponding to $v_1,v_2$ by \eqref{IdenAppCech}.
Since we assume that
$\tilde U_{\alpha} \cap \tilde U_{\beta} = \emptyset$ for any 
$\alpha,\beta \in I \setminus \{ \alpha_0 \}$,
it is sufficient to calculate 
\begin{equation}\label{2025_12_17_13_54}
\left[ -\left\{ \mathrm{Tr} \left( \eta_{\nabla}(u^{(1)}_{\alpha_0\alpha}) v^{(2)}_{\alpha} \right)
- \mathrm{Tr} \left(v^{(1)}_{\alpha_0} \eta_{\nabla}(u^{(2)}_{\alpha_0\alpha}) \right)
\right\}_{\alpha \in I \setminus \{ \alpha_0 \}}  \right] ,
\end{equation}
which is an element of $H^1(\mathbb{P}^1,\Omega_{\mathbb{P}^1}^1)$.

First we will calculate the cocycle in \eqref{2025_12_17_13_54} for $\alpha=q_j$
($j=1,2,\ldots,n-3$). 
We have that
\begin{equation}\label{2025_12_17_13_57}
\begin{aligned}
&\mathrm{Tr} \left( \eta_{\nabla}(u^{(1)}_{\alpha_0q_j}) v^{(2)}_{q_j} \right)
- \mathrm{Tr} \left(v^{(1)}_{\alpha_0} \eta_{\nabla}(u^{(2)}_{\alpha_0q_j}) \right) \\
&=
\mathrm{Tr} \left( (\bar\phi_{q_j} \circ 
\eta_{\nabla}(u^{(1)}_{\alpha_0q_j}) 
\circ \bar\phi_{q_j}^{-1}) \circ ( \bar\phi_{q_j} \circ 
v^{(2)}_{q_j} \circ \bar\phi_{q_j}^{-1} )\right) \\
&\qquad - \mathrm{Tr} \left(
( \bar\phi_{\alpha_0} \circ v^{(1)}_{\alpha_0} 
\circ \bar\phi_{\alpha_0}^{-1}) \circ ( \bar\phi_{\alpha_0} \circ 
\eta_{\nabla}(u^{(2)}_{\alpha_0q_j}) 
\circ \bar\phi_{\alpha_0}^{-1}) \right) .
\end{aligned}
\end{equation}
Here remark that we have the following equalities:
$$
\begin{aligned}
\bar\phi_{\alpha_0} \circ  u^{(2)}_{\alpha_0 q_j} \circ \bar\phi_{\alpha_0}^{-1} 
&= 
M_{\alpha_0q_j}
\begin{pmatrix}
0 & \frac{ v_2[ \zeta_j]}{x-q_j} \\
0 & \frac{v_2[q_j]}{x-q_j}
\end{pmatrix} 
M_{\alpha_0q_j}^{-1} \\
&=
\begin{pmatrix}
0 & v_2[\zeta_j] + \frac{\zeta_j v_2[ q_j]}{x-q_j} \\
0 & \frac{v_2[q_j]}{x-q_j}
\end{pmatrix}.
\end{aligned}
$$
By using 
\eqref{VarKS},
\eqref{VarKS+A},
\eqref{VarKSatiyah}, \eqref{VarConnAlpha0}, and \eqref{VarConnqj},
the right hand side of \eqref{2025_12_17_13_57} 
is transformed into
$$
\begin{aligned}
&\mathrm{Tr} \left(
\begin{pmatrix}
0 & \frac{ v_1[ \zeta_j]}{x-q_j} \\
0 & \frac{v_1[q_j]}{x-q_j}
\end{pmatrix} 
\begin{pmatrix}
- v_2[\zeta_j  \gamma_0(x)] & 
v_2[\frac{ \beta_0(x) - \zeta_j  \delta_0(x) - \zeta_j^2   \gamma_0(x)}{x-q_j}] \\
v_2[(x-q_j) \gamma_0(x)] & 
v_2[ \delta_0(x)-\frac{1}{x-q_j}] + v_2[\zeta_j  \gamma_0(x)] 
\end{pmatrix}\operatorname{d}\!x \right)\\
&\qquad -
\mathrm{Tr} \left(
\begin{pmatrix}
0 & v_1[ \beta_0(x)] \\
v_1[ \gamma_0(x)] & v_1[ \delta_0(x)]
\end{pmatrix} 
\begin{pmatrix}
0 & v_2[\zeta_j] + \frac{\zeta_j v_2[ q_j]}{x-q_j} \\
0 & \frac{v_2[q_j]}{x-q_j}
\end{pmatrix}  \operatorname{d}\!x\right) .
\end{aligned}
$$
By calculating it, we have the following form:
$$
\begin{aligned}
&\frac{ v_1[ \zeta_j]}{x-q_j} v_2[(x-q_j) \gamma_0(x)] 
+ \frac{v_1[q_j]}{x-q_j}
\left(  v_2[ \delta_0(x)-\frac{1}{x-q_j}] + v_2[\zeta_j \gamma_0(x)] \right)\\
&\qquad -v_1[ \gamma_0(x)] \left( v_2[\zeta_j]
+ \frac{\zeta_j v_2[q_j ]}{x-q_j} \right)
- v_1[ \delta_0(x)]  \frac{v_2[q_j]}{x-q_j}  \\
&=-\frac{ v_1[ \zeta_j]  \gamma_0(x) v_2[q_j]}{x-q_j} 
+ v_1[ \zeta_j]v_2[ \gamma_0(x)] + \frac{v_1[q_j]}{x-q_j}
\left(  v_2[ \delta_0(x)-\frac{1}{x-q_j}] + v_2[\zeta_j  \gamma_0(x)] \right)\\
&\qquad 
-v_1[ \gamma_0(x)]v_2[\zeta_j]
-   \frac{\zeta_j v_1[\gamma_0(x)] v_2[q_j ]}{x-q_j}
- v_1[\delta_0(x)]  \frac{v_2[q_j]}{x-q_j} \\
&= \frac{  - \left(v_1[ \zeta_j  \gamma_0(x)] 
+ v_1[ \delta_0(x)-\frac{1}{x-q_j}] \right)v_2[q_j]
+v_1[q_j]\left( v_2[\zeta_j  \gamma_0(x)]
+ v_2[ \delta_0(x)-\frac{1}{x-q_j}]  \right)}{x-q_j}\\
&\qquad + v_1[ \zeta_j ]v_2[ \gamma_0(x)] -v_1[ \gamma_0(x)]v_2[\zeta_j]
-\frac{v_1[q_j]v_2[q_j]}{(x-q_j)^3}.
\end{aligned}
$$
Then we have that the residue of \eqref{2025_12_17_13_57} at $q_j$ is 
\begin{equation}\label{2026_1_17_12_26_1}
- v_1[p_j] v_2[q_j] + v_1[q_j] v_2[p_j] .
\end{equation}
Here $p_j$ is defined in \eqref{Def_Pj_Ktil}.

Second we will calculate the cocycle in \eqref{2025_12_17_13_54} for $\alpha=t_i$
($i=1,2,\ldots,n-1$).
We have that 
\begin{equation}\label{2025_12_17_14_07}
\begin{aligned}
&\mathrm{Tr} \left( \eta_{\nabla}(u^{(1)}_{\alpha_0t_i}) v^{(2)}_{t_i} \right)
- \mathrm{Tr} \left(v^{(1)}_{\alpha_0} \eta_{\nabla}(u^{(2)}_{\alpha_0t_i}) \right) \\
&=
\mathrm{Tr} \left( (\bar\phi_{t_i} \circ 
\eta_{\nabla}(u^{(1)}_{\alpha_0t_i}) 
\circ \bar\phi_{t_i}^{-1}) \circ ( \bar\phi_{t_i} \circ 
v^{(2)}_{t_i} \circ \bar\phi_{t_i}^{-1} )\right) \\
&\qquad - \mathrm{Tr} \left(
( \bar\phi_{t_i} \circ v^{(1)}_{\alpha_0} 
\circ \bar\phi_{t_i}^{-1}) \circ ( \bar\phi_{t_i} \circ 
\eta_{\nabla}(u^{(2)}_{\alpha_0t_i}) 
\circ \bar\phi_{t_i}^{-1}) \right) .
\end{aligned}
\end{equation}
By using the cocycle condition 
$$
 v^{(1)}_{\alpha_0} 
=  v^{(1)}_{t_i} - \nabla \circ \eta_{\nabla} (u^{(1)}_{\alpha_0t_i})
+\eta_{\nabla} (u^{(1)}_{\alpha_0t_i}) \circ \nabla ,
$$
the cocycle \eqref{2025_12_17_14_07}
is transformed into
\begin{equation}\label{2025_12_17_14_54}
\begin{aligned}
&\mathrm{Tr} \left( (\bar\phi_{t_i} \circ 
\eta_{\nabla}(u^{(1)}_{\alpha_0t_i}) 
\circ \bar\phi_{t_i}^{-1}) \circ ( \bar\phi_{t_i} \circ 
v^{(2)}_{t_i} \circ \bar\phi_{t_i}^{-1} )\right)  \\
&\quad  - \mathrm{Tr} \left(
( \bar\phi_{t_i} \circ v^{(1)}_{t_i} 
\circ \bar\phi_{t_i}^{-1}) \circ ( \bar\phi_{t_i} \circ 
\eta_{\nabla}(u^{(2)}_{\alpha_0t_i}) 
\circ \bar\phi_{t_i}^{-1}) \right)  \\
&\qquad +\mathrm{Tr} \left(
( \bar\phi_{t_i} \circ (\nabla \circ \eta_{\nabla} (u^{(1)}_{\alpha_0t_i})
-\eta_{\nabla} (u^{(1)}_{\alpha_0t_i}) \circ \nabla )\circ \bar\phi_{t_i}^{-1}) 
\circ ( \bar\phi_{t_i} \circ 
\eta_{\nabla}(u^{(2)}_{\alpha_0t_i}) 
\circ \bar\phi_{t_i}^{-1}) \right) .
\end{aligned}
\end{equation}
Now we calculate the first term and the second term of \eqref{2025_12_17_14_54}. 
We have that 
$$
\begin{aligned}
&\bar\phi_{t_i} \circ 
\eta_{\nabla}(u^{(k)}_{\alpha_0t_i}) 
\circ \bar\phi_{t_i}^{-1} \\
&=\left( -v[t_i] \frac{\partial }{\partial x_{t_i}}
+\begin{pmatrix}
0 & -\nu^{(i)}_0 v_k[T'(t_i)] \\
0 & 0
\end{pmatrix}  \right)
-  (-v[t_i]) \left(\frac{\partial }{\partial x_{t_i}}+
\begin{pmatrix}
\alpha_{t_i} & \beta_{t_i} \\
\gamma_{t_i} &  \delta_{t_i}
\end{pmatrix}  \right) \\ 
&=\begin{pmatrix}
0 & -\nu^{(i)}_0 v_k[T'(t_i)] \\
0 & 0
\end{pmatrix}
+ v_k[t_i]  \begin{pmatrix}
\alpha_{t_i} & \beta_{t_i} \\
\gamma_{t_i} &  \delta_{t_i}
\end{pmatrix} 
\end{aligned}
$$
for $k=1,2$.
By \eqref{2025_1_17_12_21}, we have 
$$
\begin{aligned}
&\mathrm{Tr} \left( (\bar\phi_{t_i} \circ 
\eta_{\nabla}(u^{(1)}_{\alpha_0t_i}) 
\circ \bar\phi_{t_i}^{-1}) \circ ( \bar\phi_{t_i} \circ 
v^{(2)}_{t_i} \circ \bar\phi_{t_i}^{-1} )\right) 
 - \mathrm{Tr} \left(
( \bar\phi_{t_i} \circ v^{(1)}_{t_i} 
\circ \bar\phi_{t_i}^{-1}) \circ ( \bar\phi_{t_i} \circ 
\eta_{\nabla}(u^{(2)}_{\alpha_0t_i}) 
\circ \bar\phi_{t_i}^{-1}) \right)  \\
&= \mathrm{Tr} \left( 
\begin{pmatrix}
0 & -\nu^{(i)}_0 v_1[T'(t_i)] \\
0 & 0
\end{pmatrix}
\begin{pmatrix}
v_2[\alpha_{t_i}] & v_2[ \beta_{t_i}] \\
v_2[ \gamma_{t_i}] & v_2[ \delta_{t_i}]
\end{pmatrix}
 \right)
- \mathrm{Tr} \left(
\begin{pmatrix}
v_1[ \alpha_{t_i}] & v_1[ \beta_{t_i}] \\
v_1[ \gamma_{t_i}] & v_1[ \delta_{t_i}]
\end{pmatrix}
\begin{pmatrix}
0 & -\nu^{(i)}_0 v_2[T'(t_i)] \\
0 & 0
\end{pmatrix}
 \right) \\
&\qquad +
v_1[t_i] \mathrm{Tr} \left( 
\begin{pmatrix}
\alpha_{t_i} & \beta_{t_i} \\
\gamma_{t_i} &  \delta_{t_i}
\end{pmatrix} 
\begin{pmatrix}
v_2[\alpha_{t_i}] & v_2[ \beta_{t_i}] \\
v_2[ \gamma_{t_i}] & v_2[ \delta_{t_i}]
\end{pmatrix}
 \right)
- v_2[t_i] \mathrm{Tr} \left(
\begin{pmatrix}
v_1[ \alpha_{t_i}] & v_1[ \beta_{t_i}] \\
v_1[ \gamma_{t_i}] & v_1[ \delta_{t_i}]
\end{pmatrix}
\begin{pmatrix}
\alpha_{t_i} & \beta_{t_i} \\
\gamma_{t_i} &  \delta_{t_i}
\end{pmatrix} 
 \right) \\
 &=-\nu^{(i)}_0 v_1[T'(t_i)] v_2[ \gamma_{t_i}] 
+ \nu^{(i)}_0 v_1[ \gamma_{t_i}]  v_2[T'(t_i)]
  +v_1[t_i] v_2 [\frac{1}{2}\mathrm{Tr}(\tilde \Omega_{t_i}^2) ] 
- v_1 [\frac{1}{2}\mathrm{Tr}(\tilde \Omega_{t_i}^2) ] v_2[t_i] .
\end{aligned}
$$
We calculate the first and second terms in the last line. 
Since
$$
 \gamma_{t_i} = \gamma_0(x) = 
\frac{1}{T'(t_i)} \cdot \frac{1}{x_{t_i}} +  \gamma_{t_i, {\rm holo}},
$$
we have
$$
\begin{aligned}
&-\nu^{(i)}_0 v_1[T'(t_i)] v_2[ \gamma_{t_i}] 
+ \nu^{(i)}_0 v_1[ \gamma_{t_i}]  v_2[T'(t_i)] \\
&=  \nu^{(i)}_0 \cdot  \frac{ v_1[T'(t_i)] v_2[ t_i] - v_1[ t_i] v_2[T'(t_i)]}{T'(t_i)}  \cdot \frac{1}{x_{t_i}^2} \\
&\quad \  +\nu^{(i)}_0 \cdot \frac{  v_1[T'(t_i)] v_2[T'(t_i)] 
-  v_1[T'(t_i)]  v_2[T'(t_i)] }{T'(t_i)^2} \cdot \frac{1}{x_{t_i}} \\
&\quad  \  \   -\nu^{(i)}_0 v_1[T'(t_i)] v_2[ \gamma_{t_i,{\rm holo}}] 
+ \nu^{(i)}_0 v_1[ \gamma_{t_i,{\rm holo}}]  v_2[T'(t_i)].
\end{aligned}
$$
Here the first term of the right hand side comes from 
the equality $(\sigma_{t_i}^*)^{-1}(1/ x_{t_i}) = (x_{t_i} -\epsilon v[t_i])/(x_{t_i}^2)$.
Thus its residue at $x_{t_i}=0$ is zero.
Now we calculate the third term of \eqref{2025_12_17_14_54} as follows.
$$
\begin{aligned}
&\mathrm{Tr} \left(
( \bar\phi_{t_i} \circ (\nabla \circ \eta_{\nabla} (u^{(1)}_{\alpha_0t_i})
-\eta_{\nabla} (u^{(1)}_{\alpha_0t_i}) \circ \nabla )\circ \bar\phi_{t_i}^{-1}) 
\circ ( \bar\phi_{t_i} \circ 
\eta_{\nabla}(u^{(2)}_{\alpha_0t_i}) 
\circ \bar\phi_{t_i}^{-1}) \right) \\
& = 
\mathrm{Tr} \left(
\left( \operatorname{d}
 \left( (g_{\alpha_0 t_i}')^{(1)}    - \langle d^{(1)}_{\alpha_0 t_i}, \tilde \Omega_{t_i} \rangle  \right) 
+\left[\tilde \Omega_{t_i},  (g_{\alpha_0 t_i}')^{(1)}   
 - \langle d^{(1)}_{\alpha_0 t_i}, \tilde \Omega_{t_i} \rangle  )  \right] \right)
\circ  \left((g_{\alpha_0 t_i}')^{(2)}   
 - \langle d^{(2)}_{\alpha_0 t_i}, \tilde \Omega_{t_i} \rangle  \right) \right) \\
& = 
\mathrm{Tr} \left(
\left(- \operatorname{d}
  (  \langle d^{(1)}_{\alpha_0 t_i}, \tilde \Omega_{t_i} \rangle  ) 
+[ \tilde \Omega_{t_i},  (g_{\alpha_0 t_i}')^{(1)}  ] \right)
\circ ((g_{\alpha_0 t_i}')^{(2)}    
- \langle d^{(2)}_{\alpha_0 t_i}, \tilde \Omega_{t_i} \rangle  ) \right) \\
& = 
\mathrm{Tr} \left(
- \operatorname{d}
 (  \langle d^{(1)}_{\alpha_0 t_i}, \tilde \Omega_{t_i} \rangle  ) 
\circ \left((g_{\alpha_0 t_i}')^{(2)}  
  - \langle d^{(2)}_{\alpha_0 t_i}, \tilde \Omega_{t_i} \rangle  \right) 
+\tilde \Omega_{t_i} 
\circ [  (g_{\alpha_0 t_i}')^{(1)} , (g_{\alpha_0 t_i}')^{(2)}  ]  )\right)  \\
& = 
\mathrm{Tr} \left(
- \operatorname{d}
  (  \langle d^{(1)}_{\alpha_0 t_i}, \tilde \Omega_{t_i} \rangle  ) 
\circ \left((g_{\alpha_0 t_i}')^{(2)}   
 - \langle d^{(2)}_{\alpha_0 t_i}, \tilde \Omega_{t_i} \rangle \right)\right) \\
& = 
\mathrm{Tr} \left(
- \operatorname{d}
  (  \langle d^{(1)}_{\alpha_0 t_i}, \tilde \Omega_{t_i} \rangle  ) 
\circ (g_{\alpha_0 t_i}')^{(2)}   
+ \frac{1}{2} \operatorname{d}
  (  \langle d^{(1)}_{\alpha_0 t_i}, \tilde \Omega_{t_i} \rangle^2  )  \right) .
\end{aligned}
$$
Here remark that $(g_{\alpha_0 t_i}')^{(k)} $ is independent of $x$ 
for $k=1,2$,
and $[  (g_{\alpha_0 t_i}')^{(1)} , (g_{\alpha_0 t_i}')^{(2)}  ]=0$ by
\eqref{VarKSatiyah}.
The residue of the third term of \eqref{2025_12_17_14_54} at $x_{t_i}=0$
is zero.
Then we have that the residue of 
\eqref{2025_12_17_14_07} at $t_i$ ($1\leq i \leq n-1$) is 
\begin{equation}\label{2026_1_17_12_26_2}
\begin{aligned}
&v_1[t_i] v_2 [
\frac{\mathrm{res}_{x=t_i} (\mathrm{Tr}(\tilde \Omega_{t_i}^2) )}{2} ] 
- v_1 [\frac{\mathrm{res}_{x=t_i} (\mathrm{Tr}(\tilde \Omega_{t_i}^2) )}{2} ] v_2[t_i]  \\
&=v_1[t_i] v_2[\tilde K_{t_i}] - v_1[\tilde K_{t_i}]v_2[t_i] .
\end{aligned}
\end{equation}
Here $\tilde K_{t_i}$ is defined in \eqref{Def_Pj_Ktil}.
Since $t_{n-2}=0$, and $t_{n-1}=1$,
we have $v_1[t_i]=v_2[t_i]=0$ for $i=n-2,n-1$.

Third we will calculate the cocycle in \eqref{2025_12_17_13_54} 
for $\alpha=t_n=\infty$.
Since $u^{(1)}_{\alpha_0\infty} = u^{(2)}_{\alpha_0\infty} =0$, 
we have that 
\begin{equation*}
\begin{aligned}
\mathrm{Tr} \left( \eta_{\nabla}(u^{(1)}_{\alpha_0\infty}) v^{(2)}_{\infty} \right)
- \mathrm{Tr} \left(v^{(1)}_{\alpha_0} \eta_{\nabla}(u^{(2)}_{\alpha_0\infty}) \right) 
=0.
\end{aligned}
\end{equation*}
By \eqref{2026_1_17_12_26_1} and 
\eqref{2026_1_17_12_26_2}, 
the image of \eqref{2025_12_17_13_54}
under the morphism $H^1(\mathbb{P}^1,\Omega_{\mathbb{P}^1}^1)
\rightarrow \mathbb{C}$
is 
$$
\sum_{j=1}^{n-3} \left(  v_1[p_j] v_2[q_j] - v_1[q_j] v_2[p_j] \right)
+ \sum_{i=1}^{n-3} \left(
 v_1[\tilde K_{t_i}]v_2[t_i] - v_1[t_i] v_2[\tilde K_{t_i}]
\right).
$$
Then we have the statement.
\end{proof}

\begin{Rem}
Since
$$
  \frac{ \delta_0(x)^2}{2} 
  =\frac{1}{2} \cdot \left(
  \frac{1}{x-q_j} + (\delta_0(x) - \frac{1}{x-q_j})|_{q_j}  + O(x-q_j)
  \right)^2 ,
$$
we have that the residue of $\frac{\delta_0(x)^2}{2} $ at $q_j$
is equal to the evaluate of $\delta_0(x) - \frac{1}{x-q_j}$ at $q_j$.
So \eqref{Def_Pj_Ktil} is transformed into
$$
\left\{ 
\begin{aligned}
p_j &:= \mathrm{res}_{x=q_j} 
\left(  \beta_0 (x) \gamma_0(x) 
+ \frac{ \delta_0(x)^2}{2} \right)  \\ 
\tilde K_{t_i}  &:= \mathrm{res}_{x=t_i} 
\left(  \beta_0 (x) \gamma_0(x) 
+ \frac{ \delta_0(x)^2}{2} \right) .
\end{aligned}
\right.
$$
This description has appeared in \cite[Theorem 1.1]{DM07}.
Theorem \ref{MainTheorem1} corresponds to 
\cite[Lemma 4.28]{DM07} where the rank is equal to 2.
\end{Rem}

\begin{Cor}\label{MainTheorem_Cor}
\it 
Let $\beta_0 (x)$, $\gamma_0(x) $, and
$\delta_0 (x)$
be the entries of the matrix \eqref{conn_matCNF} 
described in \eqref{1stGamma} and \eqref{1stBetaDelta}.
We set 
$$
\begin{aligned}
\eta_j &:= - \zeta_j \gamma_0(q_j) \\
K_{t_i}  &:= \mathrm{res}_{x_{t_i}=0} 
\left(  \beta_0 (x_{t_i}) \gamma_0(x_{t_i}) \right).
\end{aligned}
$$
for $i,j =1,2,\ldots , n-3$.
Here $x_{t_i} := x-t_i$, and $\zeta_j$ is the residue of $\beta_0 (x)$
at $q_j$.
Let $\omega_{{\rm IMD},\mathbf{x}}$ be the 
2-form on $\mathcal{M}^{\rm irr}_{n}(\boldsymbol{\nu})^0$
at $\mathbf{x}$ defined by \eqref{2020.5.11.14.00}.
Then, by the identification \eqref{IdenAppCech},
we have the following equality:
\begin{equation}\label{Desc_IMD_Cor}
\begin{aligned}
- \omega_{{\rm IMD},\mathbf{x}} 
= \sum_{j=1}^{n-3} d \eta_j \wedge d q_j 
-\sum_{i=1}^{n-3}d K_{t_i } \wedge dt_i .
\end{aligned}
\end{equation}
\end{Cor}

\begin{proof}
By \eqref{1stBetaDelta}, we have
$$
\begin{aligned}
\left. \left( \delta_0 -\frac{1}{x-q_j} \right) \right|_{q_j}
= \sum_{i=1}^{n-1} \frac{ \nu_0^{(i)} +\nu_1^{(i)}}{q_j-t_i} 
+ \sum_{1\leq k\leq n-3, k\neq j} \frac{1}{q_j-q_k}.
\end{aligned}
$$
So 
$$
p_j = - \eta_j +\sum_{i=1}^{n-1} \frac{ \nu_0^{(i)} +\nu_1^{(i)}}{q_j-t_i} 
+ \sum_{1\leq k\leq n-3, k\neq j} \frac{1}{q_j-q_k}.
$$
Here remark that $t_{n-2}=0,t_{n-1}=1$.
Since
$$
d p_j \wedge d q_j
= - d\eta_j \wedge d q_j
+\sum_{i=1}^{n-3} \frac{ \nu_0^{(i)} +\nu_1^{(i)}}{(q_j-t_i)^2} 
dt_i \wedge d q_j
+ \sum_{1\leq k\leq n-3, k\neq j} \frac{dq_k \wedge d q_j}{(q_j-q_k)^2},
$$
we have
$$
\sum_{j=1}^{n-3}d p_j \wedge d q_j
= - \sum_{j=1}^{n-3} d\eta_j \wedge d q_j
+ \sum_{j=1}^{n-3}\sum_{i=1}^{n-3} \frac{ \nu_0^{(i)} +\nu_1^{(i)}}{(q_j-t_i)^2} 
dt_i \wedge d q_j.
$$

On the other hand, 
by \eqref{1stBetaDelta}, we have
$$
\begin{aligned}
\delta_0 =
\frac{ \nu_0^{(i)} +\nu_1^{(i)}}{x- t_i} 
+ \left( \sum_{1\leq m\leq n-1, m\neq i} \frac{ \nu_0^{(m)} +\nu_1^{(m)}}{t_i- t_m} 
+ \sum_{k=1}^{n-3} \frac{1}{t_i-q_k} \right) +O(x-t_i).
\end{aligned}
$$
So we have
$$
\mathrm{res}_{x=t_i} \left(  \frac{\delta_0(x)^2}{2}  \right)
=(\nu_0^{(i)} +\nu_1^{(i)})
\left( \sum_{1\leq m\leq n-1, m\neq i} \frac{ \nu_0^{(m)} +\nu_1^{(m)}}{t_i- t_m} 
+ \sum_{k=1}^{n-3} \frac{1}{t_i-q_k} \right).
$$
Then $d\tilde K_{t_i} \wedge dt_i$ is equal to
$$
\begin{aligned}
& d K_{t_i} \wedge dt_i \\
& \ \ \ +  \sum_{1\leq m\leq n-3, m\neq i} 
 \frac{ (\nu_0^{(i)} +\nu_1^{(i)})(\nu_0^{(m)} +\nu_1^{(m)} )}{(t_i- t_m)^2} 
dt_m \wedge dt_i
+ \sum_{k=1}^{n-3} \frac{(\nu_0^{(i)} +\nu_1^{(i)})}{(t_i-q_k)^2} dq_k \wedge dt_i .
\end{aligned}
$$
Thus we have 
$$
\begin{aligned}
 \sum_{i=1}^{n-3}d \tilde K_{t_i} \wedge dt_i 
= \sum_{i=1}^{n-3}d K_{t_i} \wedge dt_i  
+  \sum_{i=1}^{n-3}
\sum_{k=1}^{n-3} \frac{(\nu_0^{(i)} +\nu_1^{(i)})}{(t_i-q_k)^2} dq_k \wedge dt_i .
\end{aligned}
$$
Finally we have 
$$
\begin{aligned}
\sum_{j=1}^{n-3}d p_j \wedge d q_j+ \sum_{i=1}^{n-3}d \tilde K_{t_i} \wedge dt_i 
= - \sum_{j=1}^{n-3}d \eta_j \wedge d q_j +\sum_{i=1}^{n-3}d K_{t_i} \wedge dt_i   .
\end{aligned}
$$
Then we have the statement.
\end{proof}

\begin{proof}[Proof of Theorem \ref{MainTheorem_Intro}]
Let
$$
\frac{\partial}{\partial t_i} \longmapsto 
\frac{\partial}{\partial t_i} 
+ \sum_{j=1}^{n-3} \left( A_j \frac{\partial}{\partial q_j} 
+ B_j  \frac{\partial}{\partial \eta_j} \right)
\quad (1\leq i \leq n-3)
$$
be the splitting induced by \eqref{FormulaIMD} via the birational morphism 
$f_{\textrm{App}}  \colon
\mathcal{M}^{\rm irr}_{n}(\boldsymbol{\nu})^0 \rightarrow 
\mathcal M_{\textrm{App}}$.
The interior product of $\omega_{{\rm IMD},\mathbf{x}}$ with the images of \eqref{FormulaIMD}
for each $\mathbf{x}$
vanishes.
By \eqref{Desc_IMD_Cor} in Corollary \ref{MainTheorem_Cor},
we have
$$
A_j = \frac{\partial K_{t_i}}{\partial \eta_j}  \quad \text{and}
\quad B_j = - \frac{\partial K_{t_i}}{\partial q_j} 
\quad (1\leq j \leq n-3).
$$
We obtain the statement of Theorem \ref{MainTheorem_Intro}.
\end{proof}

\section{Calculation for Garnier system}\label{Sect_Garnier_Systems}

In this section, we will derive the Painlev\'e VI equation and the Garnier system 
by Corollary \ref{MainTheorem_Cor}.
For some technical calculations, we will refer to \cite{IKSY}.

\subsection{Calculation for Painlev\'e VI}\label{SubSect_PainleveVI}

Now we set $n=4$ and $d=-1$.
Here $d$ is the degree of the underlying rank 2 vector bundles. 
The assumption $d=-1$ appeared in Section \ref{SubSect:AppGL2}. 
By the condition $d=-1$, it is easy to describe the theory of apparent singularities. 
As in \cite[Section 3.1.3]{IIS},
by tensoring a line bundle with a logarithmic connection,
we may transform quasi-parabolic connections into 
quasi-parabolic connections 
such that one of the eigenvalues of the residue matrices
at $t_i$ ($1\leq i \leq n-1$) is zero. 
So we may assume that 
the eigenvalues of the residue matrices 
of our quasi-parabolic connections at $t_i$ ($1\leq i \leq n$)
are as follows:
$$
\begin{pmatrix}
 x=t_1 & x=0 & x=1 & x = \infty \\ 
 0& 0 & 0 &  \theta_1 \\
 \kappa_{1}   & \kappa_{2} & \kappa_{3} & \theta_2 
\end{pmatrix}.
$$
We have the Fuchs relation
$$
\kappa_1+\kappa_2+\kappa_3+\theta_1+\theta_2 =1.
$$
Let
$$
\Omega_{0} ' := 
\begin{pmatrix}
0 &\beta_0(x) \\
 \gamma_0(x) &  \delta_0(x)
\end{pmatrix} \operatorname{d}\! x
$$
be the connection matrix in \eqref{conn_matCNF}.
In this case, the entries have the following form: 
$$
\left\{ 
\begin{aligned}
 \gamma_0(x)  &=\frac{1}{x(x-1)(x-t)} \\
 \beta_0(x)  &= 
\frac{\zeta}{x-q} +\tilde c - \theta_1\theta_2 x  \\
 \delta_0 (x) &= \frac{1}{x - q} + \frac{\kappa_1}{x} 
+ \frac{\kappa_2}{x - 1} + \frac{\kappa_3}{x - t}.
\end{aligned}
\right.
$$
Here $\tilde c$ is independent of $x$. 
Now we calculate $\tilde c$ by using the condition \eqref{Con_Apparent}
that $[q:1]$ is an apparent singularity. 
That is, we consider the condition 
$$
\left( \beta_0(x) - \zeta  \delta_0(x) - \frac{\zeta^2}{x(x-1)(x-t)} \right)|_{q}
=  0.
$$
The left hand side is equal to
$$
 \tilde c - \theta_1\theta_2 q
- \frac{\kappa_1 \zeta}{q} 
- \frac{\kappa_2\zeta}{q - 1} 
- \frac{\kappa_3\zeta}{q- t}
 - \frac{\zeta^2}{q(q-1)(q-t)}.
$$
So we have 
$$
\begin{aligned}
\tilde c &=\frac{\zeta^2}{q(q-1)(q-t)} + 
\left( \frac{\kappa_1 }{q} 
+ \frac{\kappa_2}{q - 1} 
+ \frac{\kappa_3}{q - t} \right)\zeta 
+\theta_1\theta_2 q .
\end{aligned}
$$
Let $\eta$ be the parameter defined in Corollary \ref{MainTheorem_Cor}:
$$
\eta = \frac{ -\zeta}{q(q-1) (q-t)} .
$$
By using $\eta$ instead of $\zeta$,
$\tilde c$ is transformed into
$$
\tilde c =
q(q-1)(q-t)\eta^2 
-\left( \kappa_1 (q-1)(q-t)
+ \kappa_2q(q-t)+ \kappa_3q(q-1) \right)\eta 
+\theta_1\theta_2 q.
$$

Now we calculate the Hamiltonian in Corollary \ref{MainTheorem_Cor}.
It is the residue of $\beta_0(x) \gamma_0(x)$ at $x=t$.
To calculate this residue, 
we transform $\beta_0$ into 
$$
\begin{aligned}
 \beta_0(x) = \beta_0(t)
 -\left(  \frac{q(q-1)\eta}{x-q}  + \theta_1\theta_2 \right) (x-t ) .
\end{aligned}
$$
Here $\beta_0(t) = q(q-1) \eta +\tilde c  - \theta_1\theta_2 t $.
If we set $K := \frac{\beta_0(t)}{t(t-1)}$,
we have 
$$
 \beta_0(x)=t(t-1)K -  \left(\frac{q(q-1)\eta}{x - q} +\theta_1\theta_2  \right) (x-t) 
$$
and 
$$
\mathrm{res}_{x=t} (\gamma_0(x) \beta_0(x))
= K.
$$
So the Hamiltonian is just $K$. 
This Hamiltonian has the following explicit description: 
$$
\begin{aligned}
K &= \frac{q(q-1) \eta +\tilde c  - \theta_1\theta_2 t }{t(t-1)}  \\
&= \frac{\eta^2 q (q-1)(q-t) 
- \eta \left(\kappa_1 (q-1)(q-t) + \kappa_2 q(q-t) +(\kappa_3-1) q(q-1) \right) 
+ \theta_1 \theta_2 (q-t)}{t(t-1)} .
\end{aligned}
$$
By \eqref{Desc_IMD_Cor}, 
the vector field of the isomonodromic deformations on $\mathcal{M}_{\rm App}$ is 
$$
\frac{\partial}{\partial t}
+ \frac{\partial K}{\partial \eta}\frac{\partial}{\partial q}
-\frac{\partial K}{\partial q}\frac{\partial}{\partial \eta}.
$$
It is equivalent to 
$$
\left\{ 
\begin{aligned}
\frac{\partial q}{\partial t} &=  \frac{\partial K}{\partial \eta} \\
\frac{\partial \eta}{\partial t} &=  -\frac{\partial K}{\partial q}.
\end{aligned}
\right. 
$$
This is the well-known Hamiltonian system of the Painlev\'e VI equation
(for example, see \cite[formula (7)]{NY}).

\begin{Rem}
Let $p$ be the parameter defined in Theorem \ref{MainTheorem1}:
$$
\begin{aligned}
p &= \zeta \gamma_0(q) +(\delta_0(x) - \frac{1}{x-q})|_{q} \\
&= - \eta + \frac{\kappa_1}{q} 
+ \frac{\kappa_2}{q - 1} + \frac{\kappa_3}{q - t}.
\end{aligned}
$$
By the following calculation 
$$
\begin{aligned}
dp \wedge dq  &= 
d\left( - \eta + \frac{\kappa_1}{q} 
+ \frac{\kappa_2}{q - 1} + \frac{\kappa_3}{q - t}  \right) \wedge dq \\
&= - d\left( \eta - \frac{\kappa_3}{q - t}  \right) \wedge dq,
\end{aligned}
$$
we have a new variable $\eta - \frac{\kappa_3}{q - t}$. 
This change of variable gives 
a B\"acklund transformation of the 
Hamiltonian system of the Painlev\'e VI equation
(for example, see \cite[formula (14)]{NY}).
\end{Rem}

\subsection{Companion normal form for Garnier system}\label{SubSect_GarnierSystem}

We set $d=-1$ and assume that $n \geq 4$.
As in the previous section,
we may assume that 
the eigenvalues of the residue matrices 
of our quasi-parabolic connections at $t_i$ ($1\leq i \leq n$)
are as follows:
$$
\begin{pmatrix}
 x=t_1 & \ldots & x=t_{n-3} & x=t_{n-2}(=0) & x=t_{n-1}(=1) & x = \infty \\ 
 0& \ldots & 0  &0 & 0 &  \theta_1 \\
 \kappa_{1} & \ldots & \kappa_{n-3}  & \kappa_{n-2} & \kappa_{n-1} & \theta_2 
\end{pmatrix}
$$
We have the Fuchs relation
$$
\sum_{i=1}^{n-1}\kappa_i+\theta_1+\theta_2 =1.
$$
Let
$$
\Omega_{0} ' := 
\begin{pmatrix}
0 &\beta_0(x) \\
 \gamma_0(x) &  \delta_0(x)
\end{pmatrix} \operatorname{d}\! x
$$
be the connection matrix in \eqref{conn_matCNF}.
In this case, the entries have the following form: 
$$
\left\{ 
\begin{aligned}
 \gamma_0(x) &= \frac{1}{T(x)}
=\frac{1}{x(x-1) \prod_{i=1}^{n-3} (x-t_i)}\\
 \beta_0(x)  &= 
\sum_{j=1}^{n-3} \frac{ \zeta_j}{x-q_j} +\tilde C(x) - \theta_1\theta_2 x^{n-3}  \\
 \delta_0 (x) &= 
 \sum_{i=1}^{n-1} \frac{\kappa_i}{x - t_i} + \sum_{j=1}^{n-3} \frac{1}{x - q_j} .
\end{aligned}
\right.
$$
Here 
$\tilde C(x)$ is a polynomial in $x$ such that $\deg(\tilde C(x)) \leq n-4$. 
Let $\eta_j$ be the parameter defined in Corollary \ref{MainTheorem_Cor}:
$$
\eta_j = \frac{ -\zeta_j}{T(q_j)}
=\frac{-\zeta_j  }{q_j(q_j-1)\prod_{i=1}^{n-3} (q_j-t_i)} \quad 
j=1,2,\ldots,n-3.
$$

We are interested in the residue of $\beta_0(x) \gamma_0(x)$ at $x=t_i$ ($1\leq i \leq n-3$).
To calculate this residue, 
we transform $\beta_0(x)$ into
$$
\begin{aligned}
\beta_0(x)  &= 
\sum_{j=1}^{n-3} \frac{\zeta_j  }{\prod_{i=1}^{n-3} (q_j-t_i)}
\frac{\prod_{i=1}^{n-3} (x-t_i)}{(x-q_j)} 
+ \tilde K (x)
- \theta_1\theta_2 \prod_{i=1}^{n-3} (x-t_i) \\
&= 
-\sum_{j=1}^{n-3}  
\frac{q_j(q_j-1)\prod_{i=1}^{n-3} (x-t_i)}{(x-q_j)} \eta_j 
+ \tilde K (x)
- \theta_1\theta_2 \prod_{i=1}^{n-3} (x-t_i)
\end{aligned}
$$
Here $\tilde K(x)$ is a polynomial in $x$ such that $\deg(\tilde K(x)) \leq n-4$. 
The relation between $\tilde K(x)$ and $\tilde C(x)$
is as follows:
$$
\tilde C(x) - \theta_1\theta_2 x^{n-3} 
= \zeta_j \cdot 
 \frac{\prod_{i=1}^{n-3} (x-t_i)- \prod_{i=1}^{n-3} (q_j-t_i)}{(x-q_j)} +  \tilde K (x)
- \theta_1\theta_2 \prod_{i=1}^{n-3} (x-t_i).
$$
We may set
$$
\begin{aligned}
\tilde K (x) := \sum_{i=1}^{n-3} 
t_i (t_i-1)K_{t_i} \cdot \frac{ T(x)}{x(x-1) (x-t_i)} .
\end{aligned}
$$
Here $K_{t_i}$ is independent of $x$.
Finally, we have
$$
\mathrm{res}_{x=t_i} ( \beta_0 (x) \gamma_0(x) ) =K_{t_i},
$$
and $K_{t_i}$
is the Hamiltonian in Corollary \ref{MainTheorem_Cor}.

Now we discuss a relation between our companion normal form 
and a scalar differential equation as in 
\cite[Section 6]{DiarraLoray}.
First we take the dual of $\Omega_0'$. 
We denote the dual of $\Omega_0'$ by $(\Omega_0')^{\vee}$.
That is, $(\Omega_0')^{\vee} = -(\Omega_0')^{\rm T}$.
Here $(\Omega_0')^{\rm T}$ is the transpose of $\Omega_0'$.
We have that 
$$
(\Omega_0')^{\vee}
= 
\begin{pmatrix}
0 & - \gamma_0(x) \\
- \beta_0(x)  & - \delta_0(x)
\end{pmatrix} \operatorname{d}\!x.
$$
We set 
$$
M_{\rm sc} := 
\begin{pmatrix}
1 & 0 \\
0  &  \frac{1}{\gamma_0(x)}
\end{pmatrix}.
$$
We transform $(\Omega_0')^{\vee}$ by $M_{\rm sc}$.
Then we have
$$
M_{\rm sc}^{-1} \operatorname{d}\! M_{\rm sc} 
+ M_{\rm sc}^{-1} (\Omega_0')^{\vee}M_{\rm sc}
= \begin{pmatrix}
0 & - 1 \\
- \beta_0(x)  \gamma_0(x) & - \delta_0(x) - \frac{\gamma_0'(x)}{\gamma_0(x)}
\end{pmatrix} \operatorname{d}\!x.
$$
This connection corresponds to 
the following scalar differential equation
\begin{equation}\label{OkamotoScalarEq}
u'' + \left( 
- \delta_0(x) - \frac{\gamma_0'(x)}{\gamma_0(x)}
\right) u' 
+(- \beta_0(x)  \gamma_0(x)) u =0.
\end{equation}
Here 
$$
\left\{ 
\begin{aligned}
- \delta_0(x) - \frac{\gamma_0'(x)}{\gamma_0(x)}
&=\sum_{i=1}^{n-1} \frac{1- \kappa_i}{x - t_i} - \sum_{j=1}^{n-3} \frac{1}{x - q_j}  \\
- \beta_0(x)  \gamma_0(x)
&=\sum_{j=1}^{n-3}  
\frac{q_j(q_j-1)}{x(x-1)(x-q_j)} \eta_j 
- \sum_{i=1}^{n-3}   \frac{ t_i (t_i-1)K_{t_i}}{x(x-1) (x-t_i)} 
+ \frac{\theta_1\theta_2}{x(x-1)}
\end{aligned}
\right.
$$
So the scalar differential equation
\eqref{OkamotoScalarEq} is just 
Okamoto's Fuchsian equation for Garnier system
(see \cite[formula (0.8)]{Kimura} or 
\cite[formula (4.1.4) of Section 3.4 (page 170)]{IKSY}).

\subsection{Calculation of the Hamiltonians}\label{Sect_Cal_Hamil_Gar}

Now we derive $K_{t_i}$ ($1\leq i \leq n-3$)
by calculating
\begin{equation}\label{Alt_Con_App}
\left.
\left( \frac{\beta_0(x) - \zeta_k  \delta_0(x) 
- \frac{\zeta_k^2}{T(x)}}{T(x)} \right) \right|_{q_k}. 
\end{equation}
The condition \eqref{Con_Apparent}
is equivalent to the condition that \eqref{Alt_Con_App} is zero 
for any $k$ ($1\leq k \leq n-3$).
The residue of $ \frac{\beta_0(x)}{T(x)} $ at $q_k$
is equal to the 
residue of $ \frac{\zeta_k \delta_0(x)}{T(x)}  $ at $q_k$.
This residue is $-\eta_k$. 
We calculate the $(x-q_k)^0$-term of 
the Laurent series of $ \frac{\beta_0(x)}{T(x)} $ at $q_k$:
$$
\left( \frac{\beta_0(x)}{T(x)} - \frac{-\eta_k}{x-q_k} \right)|_{q_k}
= -\sum_{j\neq k} \frac{q_j(q_j-1)\eta_j}{q_k (q_k-1)(q_k-q_j)}
+ \frac{\eta_k}{q_k} + \frac{\eta_k}{q_k-1}
+ \sum_{i=1}^{n-3} E_{ki} K_{t_i} - \frac{\theta_1\theta_2}{q_k (q_k-1)}.
$$
Here we set 
$$
E_{ki} :=  \frac{ t_i (t_i-1)}{q_k(q_k-1) (q_k-t_i)} .
$$
Next we calculate the $(x-q_k)^0$-term of 
the Laurent series of $\frac{\zeta_k \delta_0(x)}{T(x)}$ at $q_k$:
$$
\begin{aligned}
\left( \frac{\zeta_k \delta_0(x)}{T(x)} - \frac{-\eta_k}{x-q_k} \right)|_{q_k}
&= -\sum_{i=1}^{n-1} \frac{\kappa_i \eta_k}{q_k-t_i}
-\sum_{j\neq k} \frac{\eta_k}{q_k-q_j} 
- \frac{T'(q_k) \zeta_k}{T(q_k)^2}  \\
&= \left( \sum_{i=1}^{n-1} \frac{1-\kappa_i}{q_k-t_i}
-\sum_{j\neq k} \frac{1}{q_k-q_j}  \right) \eta_k.
\end{aligned}
$$
Then the condition that \eqref{Alt_Con_App} is zero 
is transformed into
$$
\begin{aligned}
\sum_{i=1}^{n-3} E_{ki} K_{t_i}
&= \eta_k^2 + \left( \sum_{i=1}^{n-1} \frac{1-\kappa_i}{q_k-t_i}
-\sum_{j\neq k} \frac{1}{q_k-q_j} 
- \frac{1}{q_k} - \frac{1}{q_k-1}\right) \eta_k \\
& \qquad -\sum_{j\neq k} \frac{q_j(q_j-1)\eta_j}{q_k (q_k-1)(q_j-q_k)}
+\frac{\theta_1\theta_2}{q_k (q_k-1)}.
\end{aligned}
$$
This is just \cite[formula (4.3.12) in Section 3.4 (page 180)]{IKSY}.
By \cite[Proposition 4.3.2 in Section 3.4 (page 179)]{IKSY},
we have 
$$
K_{t_i} = M_i \sum_{k=1}^{n-3} M^{k,i} \left\{ \eta_k^2  
-  \sum_{m=1}^{n-1} \frac{\kappa_m -\delta_{im}}{q_k - t_m} \eta_k
+\frac{\theta_1\theta_2}{q_k (q_k-1)}\right\} \quad (i=1,2,\ldots,n-3),
$$
which are just the Hamiltonians \eqref{GarnierSystem_Hamil_Intro} in Introduction.
Here we set 
$$
\left\{ 
\begin{aligned}
M_i &:= - \frac{\Lambda (t_i)}{T'(t_i)}, \\
M^{k,i} &:= \frac{T(q_k)}{(q_k-t_i) \Lambda'(q_k)},
\end{aligned}
\right.
$$
$T(x) = \prod_{i=1}^{n-1}(x-t_i)$
and
$\Lambda (x) = \prod_{j=1}^{n-3}(x-q_j)$.
By the Fuchs relation, we have
$$
\theta_1 \theta_2 = 
\frac{1}{4} \left( (\sum^{n-1}_{i=1} \kappa_i -1 )^2 - (\theta_1-\theta_2)^2 \right)
$$

By \eqref{Desc_IMD_Cor}, 
the vector field of the isomonodromic deformations on $\mathcal{M}_{\rm App}$ is 
$$
\frac{\partial}{\partial t_i}
+  \sum_{j=1}^{n-3}\frac{\partial K_{t_i}}{\partial \eta_j}\frac{\partial}{\partial q_j}
-\frac{\partial K_{t_i}}{\partial q_j}\frac{\partial}{\partial \eta_j}.
$$
It is equivalent to 
$$
\left\{ 
\begin{aligned}
\frac{\partial q_j}{\partial t_i} &=  \frac{\partial K_{t_i}}{\partial \eta_j} \\
\frac{\partial \eta_j}{\partial t_i} &=  -\frac{\partial K_{t_i}}{\partial q_j}.
\end{aligned}
\right. 
$$
This is the well-known Hamiltonian system of the Garnier system.


\begin{thebibliography}{1}





\bibitem[BHH16]{BHH16}
I.\ Biswas, V.\ Heu, J.\ Hurtubise,
{\it Isomonodromic deformations of logarithmic connections and stability}, 
Math.\ Ann., {\bf 366} (1-2): 121--140, 2016.


\bibitem[BHH20]{BHH20}
I.\ Biswas, V.\ Heu, J.\ Hurtubise, 
{\it Isomonodromic deformations of logarithmic connections and 
stable parabolic vector bundles}, 
Pure and Applied Mathematics Quarterly {\bf 16} (2020), pp. 191--227.


\bibitem[Boa01]{Boal}
P.\ Boalch, 
{\it Symplectic manifolds and isomonodromic deformations}, 
Adv.\ Math., {\bf 163} (2001), 
137--205.



\bibitem[Che12]{Chen}
T. Chen, 
{\it The associated map of the nonabelian Gauss--Manin connection},
Cent. Eur. J. Math., {\bf 10}(4):1407--1421, 2012.


\bibitem[DL22]{DiarraLoray}
K. Diarra, F. Loray, 
{\it Normal forms for rank two linear irregular differential equations and moduli spaces},
Period. Math. Hungar. {\bf 84} (2022) 303--320.



\bibitem[DM07]{DM07}
B.\ Dubrovin, M.\ Mazzocco, 
{\it Canonical structure and symmetries of the Schlesinger equations}, 
Comm.\ Math.\ Phys.\ {\bf 271} (2007), no.2, 289--373.


\bibitem[Fuch]{Fuchs}
R.\ Fuchs,
{\it \"Uber lineare homogene Differentialgleichungen zweiter Ordnung mit drei 
im Endlichen gelegene wesentlich singul\"aren Stellen}, 
Math. Ann. {\bf 63} (1907), 301--321.



\bibitem[Gar]{Gar}
R.\ Garnier,
{\it Sur des \'equations diff\'erentielles du troisi\`eme ordre 
dont l'int\'egrale g\'en\'erale est uniforme et sur une classe 
d'\'equations nouvelles d'ordre sup\'erieur dont l'int\'egrale 
g\'en\'erale a ses points critiques fixes},
Ann.\ Sci.\  Ecole Norm.\ Sup., {\bf 29} (1912), 1--126.

     

\bibitem[Hit97]{Hitchin}
N.\ J.\ Hitchin, 
{\it Geometrical aspects of Schlesinger's equation}, 
J.\ Geom.\ Phys.\ {\bf 23} (3-4) (1997) 287--300.



\bibitem[Hur08]{Hurt}
J.\ Hurtubise,  
{\it On the geometry of isomonodromic deformations}, 
J. Geom. Phys. {\bf 58} (2008), 1394--1406.


 
\bibitem[Ina13]{Ina}
M.-a.\ Inaba,
{\it Moduli of parabolic connections on curves and the Riemann-Hilbert correspondence}, 
J. Algebraic Geom. {\bf 22} (2013), no. 3, 407--480.
 

\bibitem[Ina19]{Ina19} 
M.-a Inaba, 
{\it Unfolding of the unramified irregular singular generalized isomonodromic deformation}, 
Bull.\ Sci.\ Math.\ {\bf 157} (2019), 102795, 121 pages.


\bibitem[Ina23]{Ina23} 
M.-a Inaba, 
{\it Moduli Space of Factorized Ramified Connections 
and Generalized Isomonodromic Deformation}, 
SIGMA {\bf 19} (2023), 013, 72 pages.

 
 \bibitem[IIS1]{IIS}
M.-A.\ Inaba, K.\ Iwasaki, M.-H.\ Saito,  
 {\it Moduli of stable parabolic connections, Riemann-Hilbert correspondence 
 and geometry of Painlev\'e equation of type VI. I},  
Publ.\ Res.\ Inst.\ Math.\ Sci.\ {\bf 42} (2006), no. 4, 987--1089. 
 
 

 
 \bibitem[IIS2]{IIS2}
M.-A.\ Inaba, K.\ Iwasaki, M.-H.\ Saito, 
{\it Moduli of stable parabolic connections, Riemann-Hilbert correspondence 
and geometry of Painlev\'e equation of type VI. II}, 
Moduli spaces and arithmetic geometry, 387-432, Adv. Stud. Pure Math., {\bf 45}, 
Math. Soc. Japan, Tokyo, 2006.


 
\bibitem[IS13]{IS}
M.-A.\ Inaba, M.-H.\ Saito,
{\it Moduli of unramified irregular singular parabolic connections on a
smooth projective curve}, 
Kyoto J. Math. {\bf 53} (2013) 433--482.


\bibitem[Iwa91]{Iwa1}
K.\ Iwasaki, 
{\it Moduli and deformation for Fuchsian projective connections on a Riemann surface}, 
J.\ Fac.\ Sci.\ Univ.\ Tokyo Sect.\ IA Math.\ {\bf 38} (1991), no. 3, 431--531.



\bibitem[Iwa92]{Iwa92}
K.\ Iwasaki, 
{\it Fuchsian moduli on a Riemann surface---its Poisson structure and 
Poincar\'{e}-Lefschetz duality},
Pacific J.\ Math.\ {\bf 155} (1992), no.2, 319--340.



\bibitem[IKSY]{IKSY}
K. Iwasaki, H. Kimura, S. Shimomura, M. Yoshida,
{\it From Gauss to Painlev\'e}, 
Aspects of Mathematics, E16, Friedr. Vieweg, Braunschweig, 1991.







\bibitem[Kaw03]{Kawa03}
S.\ Kawai, 
{\it Isomonodromic deformation of Fuchsian projective connections on elliptic curves}, 
Nagoya Math.\ J.\ {\bf 171} (2003), 127--161.



\bibitem[Kim89]{Kimura}
H. Kimura, 
{\it The degeneration of the two-dimensional Garnier system and the polynomial Hamiltonian
structure},
Ann.\ Mat.\ Pura Appl.\ {\bf 155} (1989), 25--74.

\bibitem[Kom22]{Ko2022}
A.\ Komyo, 
{\it Hamiltonian structures of isomonodromic deformations 
on moduli spaces of parabolic connections}, 
J.\ Math.\ Soc.\ Japan {\bf 74} (2022), no.~2, 473--519.


\bibitem[Kom24]{Ko2024}
A. Komyo, 
{\it Description of generalized isomonodromic deformations 
of rank-two linear differential equations using apparent singularities}, 
Publ.\ Res.\ Inst.\ Math.\ Sci.\ {\bf 60} (2024), no.~1, 185--269.



\bibitem[KLSS]{KLSS}
A. Komyo, F. Loray, M.-H.\ Saito and Sz. Szab\'o, 
{\it Canonical coordinates for moduli spaces of rank two irregular connections on curves},
to appear in Algebraic Geometry (arXiv:2309.05012). 




\bibitem[KS19]{KS19}
A.\ Komyo, M.-H.\ Saito, 
{\it Explicit description of jumping phenomena on moduli spaces 
of parabolic connections and Hilbert schemes of points on surfaces}, 
Kyoto J.\ Math.\ {\bf 59} (2019), no.3, 515--552.





\bibitem[Kri02]{Krich02}
I.\ Krichever, 
{\it Isomonodromy equations on algebraic curves, 
canonical transformations and Whitham equations}, 
Mosc.\ Math.\ J.\ {\bf 2} (2002), no.4, 717--752, 806.



\bibitem[LL24]{LL24}
A.\ Landesman, D.\ Litt, 
{\it Geometric local systems on very general
curves and isomonodromy}, 
eng. In: Journal of the American Mathematical 
Society 37.3 (2024), pp. 683--729.






\bibitem[LSS12]{LSS}
F.\ Loray, M.-H.\ Saito, C.\ Simpson, 
{\it Foliations on the moduli space of rank two connections on the projective line minus four points}, 
In Geometric and differential Galois theories, 
volume {\bf 27} of S\'emin.\ Congr., pages 115--168. 
Soc.\ Math.\ France, Paris, 2012.



\bibitem[MA24]{MA}
O.\ Marchal, M.\ Alameddine, 
{\it Isomonodromic and isospectral deformations of 
meromorphic connections: the $\mathfrak{sl}_2(\mathbb{C})$ case},
Nonlinearity, {\bf 37}, 2024.


\bibitem[MOA25]{MOA}
O.\ Marchal, N.\ Orantin, M.\ Alameddine, 
{\it Hamiltonian representation of isomonodromic
deformations of general rational connections on $\mathfrak{gl}_2(\mathbb{C})$},
Nonlinearity, {\bf 38}, 2025.



\bibitem[NY02]{NY}
M. Noumi, Y. Yamada, 
{\it A new Lax pair for the sixth Painlev\'e{} equation associated with 
$\widehat{\mathfrak{so}}(8)$}, in Microlocal analysis and complex Fourier analysis, 238--252, 
World Sci. Publ., River Edge, NJ, 2002.



\bibitem[Obl05]{Obl05}
S.\ Oblezin, 
{\it Isomonodromic deformations of $sl(2)$ Fuchsian systems on the Riemann sphere},
Mosc.\ Math.\ J.\ {\bf 5} (2005), no.2, 415--441.


\bibitem[Oka86]{Ok86}
K. Okamoto, 
{\it Isomonodromic deformation and Painlev\'e{} equations, and the Garnier system}, 
J. Fac. Sci. Univ. Tokyo Sect. IA Math. {\bf 33} (1986), no.~3, 575--618.



\bibitem[Sak18]{Sak18}
H.\ Sakai, 
{\it Isomonodromic deformation and 4-dimensional Painlev\'e-type equations}, 
MSJ Memoir,  vol.\ {\bf 37} (2018), pp.6--24. 












\bibitem[Sza13]{Szabo13}
S.\ Szab\'{o},
{\it The dimension of the space of Garnier equations 
with fixed locus of apparent singularities},
Acta Sci.\ Math.\ (Szeged) {\bf 79} (2013), no.1-2, 107--128.



\bibitem[Won12]{Wong}
M. L. Wong, 
{\it An interpretation of some {H}itchin {H}amiltonians 
in terms of isomonodromic deformation},
J.\ Geom.\ Phys.,
{\bf 62},
(2012), 
no.6, 1397--1413.


\bibitem[Yam19]{Yamakawa-1}
D.\ Yamakawa, 
{\it Fundamental two-forms for isomonodromic deformations},  
J.\ Integrable Syst.\ {\bf 4} (2019), no. 1, 1--35. 


\end{thebibliography}
\end{document}